\documentclass[notitlepage,11pt,reqno]{amsart}

\usepackage{amsopn,esint,nicefrac}
\usepackage{mathabx}
\usepackage[final]{hyperref}
\usepackage[T1]{fontenc}
\usepackage{graphicx}
\usepackage{bbm}

\usepackage[utf8]{inputenc}
\usepackage{apptools}
\AtAppendix{\counterwithin{lemma}{section}} 
\usepackage[margin=1in]{geometry}
\allowdisplaybreaks
\newcommand{\stkout}[1]{\ifmmode\text{\sout{\ensuremath{#1}}}\else\sout{#1}\fi}

\newcommand{\R}{\mathbb{R}}

\newcommand{\Rn}{\mathbb{R}^n}
\usepackage{graphicx,enumitem,dsfont,upgreek}
 \usepackage[dvips]{epsfig}
 \usepackage[mathscr]{eucal}
\usepackage{amscd}
\usepackage{amssymb,nicefrac}
\usepackage{amsthm}
\usepackage{amsmath}
\usepackage{latexsym}
\usepackage{dsfont}
\usepackage{upref}
\usepackage{hyperref}

\usepackage{color}
\theoremstyle{plain}

\newtheorem{thm}{Theorem}[section]
\theoremstyle{plain}
\newtheorem{lem}[thm]{Lemma}
\newtheorem{prop}[thm]{Proposition}
\newtheorem{cor}[thm]{Corollary}

\newtheorem{rem}{Remark}[section]
\theoremstyle{definition}
\newtheorem*{maintheorem*}{Main Theorem}
\newtheorem*{maincorollary*}{Main Corollary}
{%
\setcounter{enumi}{0}

\begin{enumerate}}%
{\end{enumerate} }

{%
\setcounter{enumi}{0}

\begin{enumerate}}%
{\end{enumerate} }

\newcommand{\norm}[1]{\ensuremath{\left\|#1\right\|}}

\newcommand{\pvint}{{\rm pv}{\int}}

\newcommand{\cone}{\ensuremath{\mathcal{C}}}
\newcommand{\cD}{\ensuremath{\mathcal{D}}}

\newcommand{\bX}{\ensuremath{\mathbb{X}}}

\newcommand{\xbar}{\ensuremath{\bar{x}}}
\newcommand{\ybar}{\ensuremath{\bar{y}}}
\newcommand{\abar}{\ensuremath{\bar{a}}}
\newcommand{\tail}{{\rm Tail}}
\newcommand{\fpLap}{{(-\Delta_p)^s}}
\newcommand{\grad}{\nabla}

\newcommand{\dx}{\ensuremath{{\rm d}x}}
\newcommand{\dy}{\ensuremath{{\rm d}y}}
\newcommand{\dz}{\ensuremath{{\rm d}z}}
\newcommand{\ds}{\ensuremath{{\rm d}s}}
\newcommand{\dr}{\ensuremath{{\rm d}r}}
\newcommand{\dd}{\ensuremath{{\rm d}}}
\newcommand{\osc}{\ensuremath{{\rm osc}}}
\newcommand{\xb}{\ensuremath{{\bar x}}}
\newcommand{\yb}{\ensuremath{{\bar y}}}
\newcommand{\ab}{\ensuremath{{\bar a}}}
\newcommand{\dt}{\ensuremath{{\rm d}t}}

\numberwithin{equation}{section} \allowdisplaybreaks

\usepackage{cancel,pdfsync}

\title[Gradient H\"older regularity for $1<p<2$]{$C^{1,\alpha}$-regularity for fractional $p$-harmonic functions with $1 < p < 2$}

\begin{document}

\author{Anup Biswas}

\author{Aniket Sen}

\address{Indian Institute of Science Education and Research-Pune, Dr.\ Homi Bhabha Road, Pashan, Pune 411008, INDIA. Emails:
{\tt anup@iiserpune.ac.in, aniket.sen@students.iiserpune.ac.in}}

\begin{abstract}
We prove that locally bounded weak solutions to $(-\Delta_p)^s u = 0$ in $B_2 \subset \mathbb{R}^n$ are  in $C^{1,\alpha}(B_1)$ whenever $s \in (0,1)$ and $p \in (1,2)$, for some $\alpha \in (0,1)$ depending only on $n, s,$ and $p$. Using a local perturbation method we then show that locally bounded weak solutions of  $(-\Delta_p)^s u = f$ in $B_2$, with $f\in L^q(B_2)$, are in $C^{1,\alpha}(B_1)$, provided $sp-\frac{n}{q}>p-1$. 
\end{abstract}

\keywords{Fractional $p$-Laplacian, $C^{1, \alpha}$ regularity, interior regularity, measurable data}
\subjclass[2020]{Primary: 35B65, 35J70, 35R09}
\maketitle


\section{Introduction}
Given a measurable function $f:B_2\to\R$, we consider local weak solutions to 
\begin{equation}\label{E1.1}
\fpLap u = f \quad \text{in } B_2,
\end{equation}
where the fractional $p$-Laplacian is defined by
$$
\fpLap u(x) = \pvint_{\Rn} |u(x)-u(y)|^{p-2}(u(x)-u(y))\frac{\dy}{|x-y|^{n+sp}}.
$$
Throughout this article, we assume that
$$
1 < p < 2 \quad \text{and} \quad s \in (0, 1).
$$
For $q > 0$ and $\gamma > 0$, we define the tail space $L^q_\gamma(\Rn)$ by
$$
L^q_\gamma(\Rn) := \left\{ u:\Rn\to\R \;:\; \int_{\Rn}\frac{|u(z)|^{q}}{1+|z|^{n+\gamma}}\dz < \infty \right\},
$$
and the associated nonlocal tail by
$$
\tail_{q, \gamma}(u; x, r) := \left(\int_{|x-z|>r}\frac{|u(z)|^q}{|x-z|^{n+\gamma}}\dz\right)^{\nicefrac{1}{q}}, \qquad r>0.
$$

The operator in \eqref{E1.1} arises naturally as the Euler--Lagrange equation associated with minimizing the fractional Gagliardo $W^{s,p}$-seminorm. Due to the interplay between its degenerate/singular nonlinear structure and nonlocal tail effects, the regularity theory of \eqref{E1.1} has attracted substantial attention over the past decade, with extensive efforts aimed at developing a nonlocal counterpart to the classical $p$-Laplace regularity theory.

Early foundational works \cite{Coz17,DKP14,DKP16,KKP16,Lin16} established qualitative H\"older regularity and Harnack inequalities. Sharp H\"older exponents were subsequently obtained in \cite{BL17,BLS18,GL24}, showing that locally bounded weak solutions to \eqref{E1.1} with $f\in L^q(B_2)$ are locally $C^{0,\gamma}$ for every $\gamma < \min\big\{1, \frac{sp-n/q}{p-1}\big\}$. Notably, this leaves open the borderline Lipschitz case when $\frac{sp-n/q}{p-1} \geq 1$. For fractional $p$-harmonic functions ($f \equiv 0$), this threshold was later improved in \cite{BDLMS24a,BDLMS24b}, establishing local $C^{0,\gamma}$ regularity for all $\gamma <\min\{1, \frac{sp}{p-2}\}$ when $p>2$, and almost Lipschitz regularity ($\gamma < 1$) when $p\in(1,2)$; these exponents were also identified independently in \cite{DKLN}. Local Lipschitz continuity for solutions with $f \in L^\infty(B_2)$ was first proved in \cite{BT25} for $sp>p-1$, and subsequently extended in \cite{BS25}, which in particular showed that fractional $p$-harmonic functions are locally Lipschitz for $p \in (1,2)$. For the Lipschitz regularity result of the parabolic model we refer to \cite{JSU,HP}, and results on the boundary regularity of the Dirichlet solutions can be found in \cite{IMS16,IMS20}.

More recently, the long-standing open question of gradient H\"older regularity was resolved in the breakthrough work of Giovagnoli, Jesus, and Silvestre \cite{GJS25} for $p \in[2, \frac{2}{1-s})$. This program was further extended to parabolic equations in \cite{GJS26} and to equations with measurable source terms in \cite{GJ26}, where $C^{1,\alpha}$ regularity was established for $p \in [2, \frac{1}{1-s})$.

The primary objective of this article is to establish local $C^{1,\alpha}$ regularity in the singular regime $p \in (1,2)$ for equations with Lipschitz right-hand sides (and, in particular, for fractional $p$-harmonic functions). Our first main result reads as follows.

\begin{thm}\label{T1.1}
Let $p \in (1,2)$ and $s \in (0,1)$. Suppose that $u \in W^{s, p}_{\rm loc}(B_2)\cap L^{p-1}_{sp}(\Rn)\cap L^\infty(B_2)$ is a local weak solution to \eqref{E1.1} with $f \in C^{0,1}(\bar{B}_2)$. Then there exist constants $\alpha \in (0, 1)$ and $C > 0$, depending only on $n, s,$ and $p$, such that
\begin{equation}\label{ET1.1A}
	\norm{u}_{C^{1, \alpha}(B_{1})} \leq C \left(\norm{u}_{L^\infty(B_2)} + \tail_{p-1,sp}(u;0,2) + \norm{f}^{\frac{1}{p-1}}_{C^{0,1}(\bar{B}_2)}\right).
\end{equation}
\end{thm}

We prove Theorem~\ref{T1.1} with Lipschitz source due to its possible application in strong comparison principle and symmetry results, see for instance \cite{BRS26}.
During the preparation of this work, a $C^{1,\alpha}$ regularity result for fractional $p$-harmonic functions was announced in \cite{CZ26} under the restriction $p \in (1, \frac{1}{1-s}\wedge 2)$ and assuming global boundedness of the solution. However, in light of the local Lipschitz regularity established in \cite{BS25}, it is natural to expect local $C^{1,\alpha}$ regularity for all $p \in (1,2)$ without global boundedness assumptions. Theorem~\ref{T1.1} confirms this expectation in full generality. Very recently we came across the work \cite{LKS26}, which was arXived a couple of days before this article, where the authors prove $C^{1,\alpha}$ regularity of fractional $p$-harmonic functions for all $p\in (1, \infty)$. Some of the ideas used there, for instance Caccioppoli estimate and linearized kernel, are similar to ours.

Finally, by combining Theorem~\ref{T1.1} with a standard perturbation argument, we obtain $C^{1,\alpha}$ regularity for equations with measurable right-hand sides $f \in L^q(B_2)$, complementing the corresponding superquadratic result in \cite{GJ26}. The following result should also be compared with the Calder\'on--Zygmund estimate of gradient in \cite{BDLM25}.

\begin{thm}\label{T1.2}
Let $p \in (1, 2)$ and $s \in (0, 1)$. Suppose that $u \in W^{s, p}_{\rm loc}(B_2)\cap L^{p-1}_{sp}(\Rn)\cap L^\infty(B_2)$ is a local weak solution to \eqref{E1.1} with $f \in L^q(B_2)$, where
$$
	sp - \frac{n}{q} > p - 1.
$$
Then there exist constants $C > 0$ and $\alpha \in (0, 1)$, depending only on $n, s, p,$ and $q$, such that
\begin{equation}\label{ET5.2A}
	\norm{u}_{C^{1,\alpha}(B_1)} \leq C \left(\norm{u}_{L^\infty(B_2)} + \tail_{p-1,sp}(u; 0, 2) + \norm{f}^{1/(p-1)}_{L^q(B_2)}\right).
\end{equation}
\end{thm}

\subsection{Our strategy and comparison.}

Since our method broadly follows the approach of \cite{GJS25}, we first recall the key steps of their proof. Assuming $u$ is sufficiently smooth, which can be justified via a suitable approximation argument, \cite{GJS25} studies the linearized equation satisfied by the directional derivatives of $u$. In the first stage, a De Giorgi-type iteration is used to obtain a geometric decay of the Lipschitz bound across dyadic balls; in particular, this yields $\norm{\grad u}_{L^\infty(B_{2^{-j}}(x_0))} \leq (1-\delta)^j$ for $j=0, 1, \ldots, N(x_0)$, where $N(x_0)=\infty$ corresponds to $\grad u(x_0)=0$. In the second stage, if $N(x_0)<\infty$, an Ishii--Lions-type argument shows that (appropriately scaled) $\grad u$ must remain close to a unit vector throughout $B_{2^{-N-1}}(x_0)$ (note that the Ishii--Lions method applies to viscosity solutions, which is justified here via the equivalence result in \cite{BM21,KKL19}). Consequently, $\grad u$ is non-degenerate in $B_{2^{-N-1}}(x_0)$. In the third stage, \cite{GJS25} leverages this non-degeneracy to verify that the nonlocal kernel of the linearized equation satisfies the ellipticity conditions in the sense of \cite{DK20,KS14}, yielding H\"older regularity of $\grad u$ in $B_{2^{-N-5}}(x_0)$. Combining these two regimes establishes full gradient H\"older regularity.

As mentioned above, we follow a similar three-stage strategy, though with key adaptations for the singular regime $p \in (1,2)$. Instead of regularizing the equation, we work directly with directional difference quotients. Unlike in \cite{GJS25}, our De Giorgi iteration is comparatively simpler because the singular nature of the kernel ($p<2$) naturally supplies a non-degenerate lower bound. We then adapt the Ishii--Lions argument of \cite{BT25,BS25,GJS25} to the setting $p\in (1,2)$. Finally, in the third stage, where we analyze an equivalent form of the linearized equation, the lower ellipticity bound comes for free; however, verifying the upper bound condition of \cite{IS20} requires a delicate argument that relies crucially on the Lipschitz continuity of $u$ and the closeness of the gradient to some unit vector $e$.

The remainder of the article is organized as follows. In Section~\ref{S-Stage1}, we prove Lemma~\ref{L2.1}, which establishes the geometric decay of the Lipschitz bound mentioned above. Gradient H\"older regularity in the non-degenerate case is proved in Section~\ref{S-stage2} via an Ishii-Lions-type argument coupled with the regularity results of \cite{IS20}. Theorem~\ref{T1.1} is then proved in Section~\ref{S-Theorem 1.1}, while Section~\ref{S-Theorem 1.2} is devoted to the proof of Theorem~\ref{T1.2}.

\section{Reducing the Lipschitz constant by domain deformation}\label{S-Stage1}
Our main result of this section is the following lemma which is analogous to \cite[Lemma 4.1]{GJS25} but for $1<p<2$. The results of this section will be derived assuming $u$ is Lipschitz, which is confirmed from the results of \cite{BS25,BT25}.
\begin{lem}\label{L2.1}
For every $r,\mu\in(0,1)$ there are $\delta,\varepsilon_1>0$ small and $K_0$ large, depending on $r,\mu,n,s,p$, and $h_*\in(0,\frac{1}{8}]$ depending only on $n$, such that the following holds. Let $0<h\leq h_*$, $e$ be a unit vector, $g\in L^\infty_{\rm loc}(B_{2^{K_0+1}})$, and let $u$ be a weak solution of $\fpLap u=g$ in $B_{2^{K_0+1}}$ with
\begin{enumerate}
\item[(i)] $u(0)=0$ and $[u]_{C^{0,1}(B_{2^l})} \leq (1-\delta)^{-l}$ for $l=0,1,\dots,K_0$;
\item[(ii)] $\mathrm{Tail}_{p-1,sp+1}(u;0,2^{K_0})\leq \varepsilon_1$;
\item[(iii)] $|\{x\in B_1:\, u(x+he)-u(x)\leq (1-r)h\}| \geq\mu$;
\item[(iv)] $[g]_{C^{0,1}(B_1)}\leq \varepsilon_1$.
\end{enumerate}
Then $u(x+he)-u(x) \leq (1-\delta)h$ for all $x\in B_{\frac{1}{2}}$.
\end{lem}

One of the key ingredients in proving the above result is our domain deformation map. Let $\delta\in (0, \frac{1}{3}]$.
We fix a smooth nondecreasing 
map $\beta:[0,\infty)\to[0,\infty)$ with $\beta=0$ in $[0,\frac{1}{2}]$, $\beta\geq 4$ on $[\frac{3}{4},1]$, 
$\beta(t)\geq 6+\log_2t$ for $t\geq 1$, and 
$|\beta^\prime(t)|+|\beta^{\prime\prime}(t)| \leq C/(1+t)$. Let $\chi$ be a smooth cut-off function, $0 \leq \chi\le1$, $\chi=1$ on $B_{2^{K_0-2}}$, $\chi=0$ outside $B_{2^{K_0-1}}$, $|\nabla\chi| \leq  C2^{-K_0}$, $|D^2\chi| \leq  C2^{-2K_0}$. We always take $K_0\ge3$, so that $\chi=1$ on $B_2$. Define
$$
\eta(x)=(1-\delta)^{\beta(|x|)}\chi(x),\quad \xi(x)=\eta(x)\,e,\quad \Theta(x)=x+h\,\xi(x),\quad u^h=u\circ\Theta,\quad w=\frac{u^h-u}{h}.
$$
It is important to note that for $|x|\leq 1/2$, $w(x)=(u(x+he)-u(x))/h$ and $w=0$
for $|x|\geq 2^{K_0-1}$. This deformation provides an alternative to the spatial truncation used in \cite{GJS25}.
One can easily verify that $\eta=1$ in $B_{\frac{1}{2}}$, $0\leq\eta\leq 1$ and 
\begin{equation}\label{E2.1}
|\grad \eta(x)|\leq \frac{C\delta}{1+|x|}+ C2^{-K_0}1_{B_{2^{K_0-2}}^c}(x),
\qquad |D^2\eta(x)|\leq C(\delta + 1_{B_{2^{K_0-2}}^c}(x))\quad \text{for all}\; x\in\Rn,
\end{equation}
for some constant $C$ dependent on $n$. Indeed, since $\delta\in (0, \frac{1}{3}]$, using monotonicity of
$(0, 1)\ni x\mapsto -x\log x - (1-x)$, we get
$|\log(1-\delta)|\leq \frac{\delta}{1-\delta}\leq \frac{3}{2}\delta$. Writing $\eta(x)=e^{\beta(|x|)\log(1-\delta)}\chi(x)$, we find
\begin{align*}
|\grad\eta(x)|&\leq |(1-\delta)^{\beta(|x|)}\log(1-\delta)\,\beta'(|x|)\,\frac{x}{|x|}\,\chi(x)|
+ |(1-\delta)^{\beta(|x|)}\,\nabla\chi(x)|
\\
&\leq C \frac{\delta}{1+|x|} + C 2^{-K_0}1_{B_{2^{K_0-2}}^c}(x),
\end{align*}
by the property of $\beta^\prime$ and $\grad\chi$. This gives \eqref{E2.1}.

Fix $h_*\in(0,\frac{1}{8}]$, depending only on $n$, small enough so that $h_*\sup_{\Rn}|\grad\eta|\leq \frac{1}{4}$. We can do it as $|\grad\eta|$ is bounded above uniformly in $K_0\geq 3$ and $\delta\leq 1/3$.
Then for $0<h \leq  h_*$, the map $\Theta$ is a diffeomorphism of $\Rn$ with 
$$\frac{3}{4}|x-y|\leq|\Theta(x)-\Theta(y)|\leq \frac{5}{4}|x-y|.
$$ 
From now on $0<h \leq  h_*$ is fixed; no constant in this section depends on $h$.

Due to the property of $\Theta$ we obtain the following. 
\begin{lem}\label{L2.2}
Suppose that hypothesis (i) of Lemma~\ref{L2.1} holds.
For $\delta\in (0, \frac{1}{3}]$ and $0<h \leq  h_*$, we have $w\leq 1$ in $B_{3/4}$, $w \leq  1-2\delta$ in $\Rn\setminus B_{3/4}$, and $w(x)=(u(x+he)-u(x))/h$ for $x\in B_{1/2}$.
\end{lem}

\begin{proof}
If $x\in B_{2^{l+1}}\setminus B_{2^l}$, $0\leq l\leq K_0-2$, the segment from $x$ to $\Theta(x)$ lies in $B_{2^{l+2}}$, and therefore, by Lemma~\ref{L2.1}(i)
$$w(x) \leq \eta(x)(1-\delta)^{-l-2} \leq (1-\delta)^{\beta(|x|)-l-2} \leq (1-\delta)^3\le1-2\delta,$$
using $\beta(|x|)\geq 6 + \log_2(|x|)\geq 6+l$ in $B^c_{2^l}$.
For $x\in B_1\setminus B_{3/4}$, using the fact $[u]_{C^{0,1}(B_2)}\leq (1-\delta)^{-1}$, we get $w \leq (1-\delta)^{4-1}\leq 1-2\delta$. In $B_{3/4}$, $w\leq\eta\leq 1$, and outside $B_{2^{K_0-1}}$, we have $w=0$.
\end{proof}

Our next result is the key ingredient for the application of De Giorgi iteration and the proof of Lemma~\ref{L2.1}. In what follows, we use $J_p(t)=|t|^{p-2}t$ for $t\in\R$. 

\begin{lem}\label{L2.3}
Let $0<h\leq h_*$ and $\delta \leq \delta_0$, where $\delta_0\in(0,\frac{1}{3}]$ will be chosen small, depending on $s$ and $p$. Let $u$ be a weak solution of $(-\Delta_p)^su=g$, $g$ is Lipschitz in $B_1$, and the conditions (i) and (ii) of Lemma~\ref{L2.1} hold. Let $\varphi$ be Lipschitz with support in $\overline{B_{3/4}}$, and $A=\{\varphi\neq0\}$. Then
\begin{align}\label{EL2.3}
&\Big|\iint_{\Rn\times\Rn}\big[J_p(u^h(x)-u^h(y))-J_p(u(x)-u(y))\big](\varphi(x)-\varphi(y))\frac{\dx\, \dy}{|x-y|^{n+sp}}\Big|\nonumber
\\
&\qquad \leq  C\,h\,\Big(\delta\,|A|^{1/2}[\varphi]_{H^\upgamma(B_1)}+(\delta+\varepsilon_2)\|\varphi\|_{L^1}\Big)+2h\,[g]_{C^{0,1}(B_1)}\,\|\varphi\|_{L^1},
\end{align}
where $C=C(n,s,p)$ is a constant, $2\upgamma=2-p+sp\in (0, 2)$, 
and $\varepsilon_2=C\big(K_0\,2^{-\upgamma K_0}+\varepsilon_1^{p-1}\big)$, which tends to $0$ as $K_0\to\infty$, $\varepsilon_1\to0$.
\end{lem}

\begin{proof}
We set $\dd\nu=|x-y|^{-n-sp}\dx\,\dy$. For $x\in\Rn$, we denote $\hat{x}=\Theta^{-1}(x)$. Then, by the definition of $\Theta$, we see that $|x-\hat{x}|\leq h \eta(\hat{x})\leq h\leq \frac{1}{8}$. Define 
$\alpha_0=\frac{\log(1/(1-\delta))}{\log 2}\Leftrightarrow 2^{-\alpha_0}=(1-\delta)$ and set $\delta_0$ small enough so that 
$$\alpha_0(p-1)\leq \upgamma\quad \text{for all}\; 0<\delta\leq \delta_0.$$
Since $\xi(x)=\eta(x) e$, we have $D\xi(x)=e\otimes\grad\eta(x)$, giving us 
${\rm det}(I+hD\xi(x))=1+h e\cdot \grad \eta(x)$. Hence, letting 
$j(x):=|{\rm det}(D\Theta^{-1}(x))|=(1+h e\cdot \grad \eta(\hat x))^{-1}$, and since $h |\grad\eta|\leq \frac{1}{4}$ by our choice of $h_*$, we obtain
\begin{equation}\label{EL2.3A}
\frac{4}{5}\leq j\leq \frac{4}{3}, \quad |j(x)-1|\leq \frac{4}{3}h |\grad \eta(\hat{x})|,
\quad |j(x)-j(y)|\leq \left(\frac{4}{3}\right)^2 h\, |e\cdot (\grad \eta(\hat{x})-\grad\eta(\hat{y}))|.
\end{equation}
Also, define $k(x, y)=\left[\frac{|x-y|}{|\hat{x}-\hat{y}|}\right]^{n+sp}$ for $x\neq y$.
Since $x-y=\hat{x}-\hat{y} + h(\eta(\hat x)-\eta(\hat y)) e$, we have
\begin{equation}\label{EL2.3B}
    |k(x, y)-1|\leq C\, h\, q(x, y), \quad \text{where}\;\; q(x, y):=\frac{|\eta(\hat x)-\eta(\hat y)|}{|\hat x-\hat y|}\leq \sup|\grad \eta|.
\end{equation}
Combining \eqref{EL2.3A} and \eqref{EL2.3B} we arrive at
\begin{equation}\label{EL2.3C}
|k(x, y)j(y)-1|\leq C\, h\, N(x, y),\quad \text{where}\;\; N(x, y)= q(x, y) + |\grad \eta(\hat{y})|.
\end{equation}
Since $\varphi$ is a valid test function, we have 
$$\iint_{\R^n\times\R^n} J_p(u(x)-u(y))(\varphi(x)-\varphi(y))\dd\nu=2\int g\varphi\dx. $$
Moreover, applying change of variables $x\mapsto\Theta(x)$, $y\mapsto\Theta(y)$, with 
$\tilde\varphi=\varphi\circ\Theta^{-1}$ we get
$$
I:=\iint J_p(u^h(x)-u^h(y))(\varphi(x)-\varphi(y))\dd\nu=\iint J_p(u(x)-u(y))\,(\tilde\varphi(x)-\tilde\varphi(y))\,k(x,y)\,j(x)\,j(y)\dd\nu .
$$
Since $\psi(x):=j(x)\tilde\varphi(x)$ is also Lipschitz with support $\Theta(\overline{B_{3/4}})\subset \overline{B_{7/8}}$, we again have
$$\iint_{\Rn\times\Rn} J_p(u(x)-u(y))(\psi(x)-\psi(y))\dd\nu=2\int g(x) j(x) \tilde \varphi(x) \dx.$$
Subtracting it from $I$,
\begin{align*}
I&=\iint J_p(u(x)-u(y))\,E(x,y)\dd\nu+2\int g(x)\,j(x)\,\tilde\varphi(x)\dx
\\
&=\iint J_p(u(x)-u(y))\,E(x,y)\dd\nu+2\int g(\Theta(x))\, \varphi(x)\dx,
\end{align*}
where
\begin{equation}\label{EL2.3D}
    E(x,y)=\tilde\varphi(x)\,j(x)\big[k(x,y)\,j(y)-1\big]-\tilde\varphi(y)\,j(y)\big[k(x,y)\,j(x)-1\big].
\end{equation}
Thus
\begin{align}\label{EL2.3E}
\mbox{LHS of \eqref{EL2.3}}&=I-2\int g\varphi\,\dx\nonumber
\\
&= \underbrace{\iint J_p(u(x)-u(y))\,E(x,y)\dd\nu}_{I_1} + \underbrace{2\int\big[g(\Theta(x))-g(x)\big]\varphi(x)\dx}_{I_2}.
\end{align}
From the Lipschitz property of $g$, we see that
$$|I_2|\leq 2[g]_{C^{0,1}(B_1)} \int |\Theta(x)-x||\varphi(x)|\dx \leq 2h\,[g]_{C^{0,1}(B_1)}\norm{\varphi}_{L^1}.$$
From \eqref{EL2.3D} we observe that 
$E$ vanishes unless $x$ or $y$ lies in $\rm{supp}(\tilde\varphi)\subset\overline{B_{7/8}}$. Thus to estimate $I_1$ we split $\Rn\times\Rn$ in $B_1\times B_1$ and $(B_1\times B_1)^c$. 

If $x, y\in B_1$, we must have $\hat{x}, \hat{y}\in B_{5/4}$, and since by \eqref{E2.1}, 
$|\grad\eta|+|D^2\eta| \leq  C\delta$ in $B_{2}$, we get $N(x, y)\leq C \delta$ from \eqref{EL2.3C}
and $|j(x)-j(y)| \leq  Ch\delta\, |x-y|$ from \eqref{EL2.3A}. Rewriting
$$
E=(\tilde\varphi(x)-\tilde\varphi(y))\,j(x)\big[k\,j(y)-1\big]+\tilde\varphi(y)\,\big(j(y)-j(x)\big),
$$
we obtain $|E| \leq  Ch\delta\,|\tilde\varphi(x)-\tilde\varphi(y)|+Ch\delta\,|\tilde\varphi(y)|\,|x-y|$ from \eqref{EL2.3C}. Again, $|J_p(u(x)-u(y))| \leq |x-y|^{p-1}$ due to the Lipschitz bound of $u$ in $B_1$. Using Cauchy-Schwarz inequality together with the fact that the integrand vanishes unless $x$ or $y$ lies in $\tilde A=\Theta(A)$, we have
\begin{align*}
\iint_{B_1\times B_1}|x-y|^{p-1}|\tilde\varphi(x)-\tilde\varphi(y)|\dd\nu
&\leq 2[\tilde\varphi]_{H^\upgamma(B_1)}\Big(\int_{\tilde A}\int_{B_1}|x-y|^{p(1-s)-n}\dy\dx\Big)^{1/2}\\
& \leq  C|\tilde A|^{1/2}[\tilde\varphi]_{H^\upgamma(B_1)},
\end{align*}
for some constant $C=C(n, s, p)$, where we use $2(p-1)-2(n+sp)+(n+2\upgamma)=p(1-s)-n$ and $p(1-s)>0$. Again, by the Lipschitz property of $\Theta$, $|\tilde A|\leq C |A|$ and 
$[\tilde\varphi]^2_{H^\upgamma(B_1)} \leq  C[\varphi]^2_{H^\upgamma(B_{9/8})}\leq C[\varphi]^2_{H^\upgamma(B_1)}+ C\|\varphi\|^2_{L^2}$, and $\|\varphi\|^2_{L^2}\leq C[\varphi]^2_{H^\upgamma(B_1)},$ since $\varphi=0$ on $B_1\setminus B_{3/4}$. Hence
\begin{equation*}
\iint_{B_1\times B_1}|x-y|^{p-1}|\tilde\varphi(x)-\tilde\varphi(y)|\dd\nu\leq C
 |A|^{1/2}[\varphi]_{H^\upgamma(B_1)}
\end{equation*}
for some constant $C=C(n,s,p)$. For the second part of $E$, we compute
$$
\iint_{B_1\times B_1}|x-y|^{p-1}\,|\tilde\varphi(y)|\,|x-y|\dd\nu=\int|\tilde\varphi(y)|\int_{B_1}|x-y|^{p(1-s)-n}\dx\,\dy \leq  C\|\varphi\|_{L^1}.
$$
Thus, altogether the contribution of $B_1\times B_1$ to $I_1$ is at most  $Ch\delta\big(|A|^{1/2}[\varphi]_{H^\upgamma(B_1)}+\|\varphi\|_{L^1}\big)$.

Next, suppose that $x\in {\rm supp}(\tilde\varphi)\subset \overline{B_{7/8}}$ and $y\notin B_1$. Since $\tilde\varphi(y)=0$, by \eqref{EL2.3C} and \eqref{EL2.3D}, we get
$$
|E(x,y)|=|\tilde\varphi(x)|\,j(x)\,|k(x, y)\,j(y)-1| \leq  Ch\,|\tilde\varphi(x)|\,N(x,y).
$$
Moreover, $|x|\leq \frac{7}{8}$, implying $\hat x\in\bar{B}_1$, $|x-y| \geq c(1+|y|)$ and $|\hat x-\hat y| \geq\tfrac45|x-y| \geq c(1+|y|)$. We bound $N$ in three regions.  
\begin{itemize}
\item[(a)] $|\hat y|\leq 2^{K_0-2}$. Then $\chi(\hat x)=\chi(\hat y)=1$ and $|\hat{y}|\leq |y|+h\leq |y|+1$. Thus, by the monotonicity of $\beta$, $(1-\delta)^{\beta(1+|y|)}\leq (1-\delta)^{\beta(|\hat{x}|)}\leq 1$ and $(1-\delta)^{\beta(1+|y|)}\leq (1-\delta)^{\beta(|\hat{y}|)}\leq 1$, and therefore, 
$$|\eta(\hat x)-\eta(\hat y)|\leq 1-(1-\delta)^{\beta(1+|y|)} \leq  C\delta\log(2+|y|),$$
while $|\nabla\eta(\hat y)| \leq  C\delta/(1+|y|)$ by \eqref{E2.1}. So $N(x, y) \leq  C\delta\log(2+|y|)/|y|$. Here we use the fact $\beta(t)=\int_{1/2}^t \beta'(s)\ds\leq C \log(2+t)$ and $1-(1-\delta)^\kappa\leq \kappa |\log (1-\delta)|$ for $\kappa\geq 0$.

\item[(b)] $|\hat y|>2^{K_0-2}$ and $|y|\le2^{K_0}$. Then 
$$|y| \geq |\hat y|-\frac{1}{8}\, >\, 2^{K_0-2}-\frac{1}{8}\, \geq\, 2^{K_0-3}.$$
Hence, using $\eta\leq 1$ and $|\hat{x}-\hat{y}|\geq c(1+|y|)$, we have $q(x, y) \leq  C/(1+|y|) \leq  C 2^{-K_0}$ and $|\nabla\eta(\hat y)| \leq  C2^{-K_0}$. So $N(x, y)\leq C2^{-K_0}$ by \eqref{EL2.3C}.
\item[(c)] $|y|>2^{K_0}$. Then $\hat y=y$ and $\eta(\hat y)=0$, $\nabla\eta(\hat y)=0$, so $N(x, y)=\eta(\hat x)/|\hat x-\hat y|\leq C /|y|$.
\end{itemize}
For $1\leq |y|\leq 2^{K_0}$, hypothesis (i) of Lemma \ref{L2.1} and $u(0)=0$ give $|u(y)|\leq 2|y|^{1+\alpha_0}$, and $|u(x)|\leq 1$.
Thus $|J_p(u(x)-u(y))|\leq C|y|^{(1+\alpha_0)(p-1)}$. Put $\kappa=(1+\alpha_0)(p-1)-sp$ and note $\kappa-1=-2\upgamma+\alpha_0(p-1)\leq-\upgamma$,
by our choice of $\delta_0$. Regions (a) and (b) contribute
\begin{align*}
\int_{1\leq |y|\leq 2^{K_0}}|J_p(u(x)-u(y))|\,N(x,y)\frac{\dy}{|x-y|^{n+sp}}
&\leq C\delta\int_1^\infty t^{\kappa-2}\log(2+t)\dt + C2^{-K_0}\int_1^{2^{K_0}}t^{\kappa-1}\dt
\\
&\leq C\delta + CK_0\,2^{-\upgamma K_0},
\end{align*}
where the first integral converges because $\kappa-2\leq-1-\upgamma$, and 
the second integration is estimated as
$$\int_1^{2^{K_0}}t^{\kappa-1}\dt\leq CK_0\,2^{K_0\max\{\kappa,0\}}\leq CK_0\,2^{K_0(1-\upgamma)}.$$
In region (c), using $|J_p(a-b)| \leq |a|^{p-1}+|b|^{p-1}$,

\begin{align*}
\int_{|y|>2^{K_0}}|J_p(u(x)-u(y))|\,N(x,y)\frac{\dy}{|x-y|^{n+sp}}
& \leq  C\int_{|y|>2^{K_0}}\frac{1+|u(y)|^{p-1}}{|y|^{n+sp+1}}\dy\\
& \leq  C2^{-K_0(sp+1)}+C\,\mathrm{Tail}_{p-1,sp+1}(u;0,2^{K_0})^{p-1},
\end{align*}

which is at most $C2^{-\upgamma K_0}+C\varepsilon_1^{p-1}$ by hypothesis (ii) of Lemma~\ref{L2.1} (note that $\gamma<1<1+sp$). 
 Multiplying by $Ch|\tilde\varphi(x)|$ and integrating in $x$, the contribution of this region to $I_1$ is at most $Ch(\delta+\varepsilon_2)\|\tilde\varphi\|_{L^1}\leq Ch(\delta+\varepsilon_2)\|\varphi\|_{L^1}$.

Now gathering these estimates in \eqref{EL2.3E} gives the lemma.
\end{proof}

Now we can provide a proof of Lemma~\ref{L2.1} using De Giorgi iteration.
\begin{proof}[Proof of Lemma~\ref{L2.1}]
Let $\delta_0$ be given by Lemma~\ref{L2.3} and $\delta\leq\delta_0$.
Let $\delta_k=(1+2^{-k})\delta$, $c_k=1-\delta_k$, $v_k=(w-c_k)_+$, $A_k=\{w>c_k\}$. By Lemma \ref{L2.2}, $A_k\subset B_{3/4}$ and $0 \leq  v_k \leq \delta_k\le2\delta$. Since $u$ is Lipschitz, $v_k$ is Lipschitz, so it is an admissible test function. For $x\neq y$ write $a=u(x)-u(y)$ and $b=h(w(x)-w(y))$, so that $a+b=u^h(x)-u^h(y)$, and define
$$
\kappa(x,y)=
\begin{cases}
\dfrac{J_p(a+b)-J_p(a)}{b} & \text{if } b\neq0,\\[2mm]
|x-y|^{p-2} & \text{if } b=0 .
\end{cases}
$$
Then $0<\kappa<\infty$ for $x\neq y$, $\kappa(x,y)=\kappa(y,x)$, and for all $x\neq y$
\begin{equation}\label{krel}
J_p(u^h(x)-u^h(y))-J_p(u(x)-u(y))=\kappa(x,y)\,b=h\,\kappa(x,y)\,(w(x)-w(y)).
\end{equation}
At this point, we recall two following elementary facts about $J_p$ for $1<p<2$, which  are used repeatedly:
\begin{align}
|J_p(a)-J_p(b)|&\leq 2|a-b|^{p-1},\label{InqA}
\\
c_p\,(|a|+|b|)^{p-2}\, \leq \frac{J_p(a+b)-J_p(a)}{b}&\leq C_p\,(|a|+|b|)^{p-2} \leq  C_p|a|^{p-2}\qquad(b\neq 0),\label{InqB}
\end{align}
for $a, b\in \R$.

For $x,y\in B_1$, we have from the hypothesis (i) that
$|a|\leq |x-y|$ and $|a+b|=|u(\Theta(x))-u(\Theta(y))|\leq (1-\delta)^{-1}\frac{5}{4}|x-y|\le2|x-y|$, hence $|b|\leq 3|x-y|$ and $|a|+|b|\le4|x-y|$. If $b\neq0$, \eqref{InqB} gives $\kappa(x, y) \geq c_p(|a|+|b|)^{p-2} \geq c_p4^{p-2}|x-y|^{p-2}$, because $p-2<0$. If $b=0$, the same lower bound holds by the definition of $\kappa$. Hence, with $c=\min\{c_p4^{p-2},1\}$,
\begin{equation}\label{EL2.1A}
\kappa(x,y) \geq c\,|x-y|^{p-2}\qquad\text{for all }x,y\in B_1,\, x\neq y .
\end{equation}
In the proof below we only require this lower bound of the kernel $\kappa$. 

Letting $n_k=(c_k-w)_+$ one has $w=c_k+v_k-n_k$ and $v_kn_k=0$, hence pointwise
$$
(w(x)-w(y))(v_k(x)-v_k(y))=(v_k(x)-v_k(y))^2+n_k(y)v_k(x)+n_k(x)v_k(y)\, \geq 0 .
$$
All three terms are nonnegative for all $x,y\in\Rn$. Therefore, restricting the integral to $B_1\times B_1$ and using \eqref{krel} and \eqref{EL2.1A} in Lemma~\ref{L2.3} with $\varphi=v_k$, we get
\begin{equation}\label{EL2.1B}
c\,[v_k]^2_{H^\upgamma(B_1)}+c\int_{B_1}\!\int_{B_1}n_k(y)v_k(x)
\frac{\dy\,\dx}{|x-y|^{n+2\upgamma}}
 \leq  C\delta|A_k|^{1/2}[v_k]_{H^\upgamma(B_1)}+\big(C(\delta+\varepsilon_2)+2\varepsilon_1\big)\|v_k\|_{L^1},
\end{equation}
using $[g]_{C^{0,1}(B_1)} \leq \varepsilon_1$ by hypothesis (iv).

Let $S=\{x\in B_1:\, u(x+he)-u(x)\leq (1-r)h\}$ be the set in assumption (iii), so $|S|\geq \mu$. For $x\in S$ the points $x+h\eta(x)e$ and $x+he$ lie in $B_2$, where $[u]_{C^{0,1}(B_2)} \leq (1-\delta)^{-1}$, giving us
$$
w(x)=\frac{u(x+he)-u(x)}{h}-\frac{u(x+he)-u(x+h\eta(x)e)}{h}\le1-r+\frac{1-\eta(x)}{1-\delta}.
$$
From the definition of $\chi$ and the monotonicity of $\beta$, in $B_1$ we have $\eta(x)=(1-\delta)^{\beta(|x|)}\geq (1-\delta)^{\beta(1)}\geq
1-\beta(1)\delta$, so $w\leq 1-r+ \frac{3}{2}\beta(1)\delta\le1-r/2$ on $S$, provided we let $\delta \leq \min \{\delta_0, r/(3\beta(1))\}$.  Recall that $c_k=1-\delta_k$ with $\delta_k=(1+2^{-k})\delta\le2\delta$, implying $c_k\ge1-2\delta$. Hence on $S$
$$
c_k-w \geq\, (1-2\delta)-\big(1-\frac{r}{2} \big)=\frac{r}{2} -2\delta\, \geq  \frac{r}{4} \qquad\text{if }\delta \leq \frac{r}{8}\wedge \frac{r}{3\beta(1)},
$$
and therefore, $n_k=(c_k-w)_+\geq r/4$ on $S$. Fix $x\in B_1$. For $y\in B_1$ we have $|x-y|<2$, giving us $|x-y|^{-n-2\upgamma}\geq 2^{-n-2\upgamma}$. Moreover, $n_k\ge0$ everywhere, $S\subset B_1$ and $|S| \geq\mu$. Thus
$$
\int_{B_1}\frac{n_k(y)}{|x-y|^{n+2\upgamma}}\dy\, \geq\, \int_S\frac r4\,2^{-n-2\upgamma}\dy\, \geq\, 2^{-n-2\upgamma-2}\,r\mu\qquad\text{for every }x\in B_1 .
$$
Multiplying by $v_k(x)\geq 0$ and integrating over $x\in B_1$ (recall that $v_k$ vanishes outside $B_{3/4}$),
$$
\int_{B_1}\!\int_{B_1}n_k(y)v_k(x)\frac{\dy\, \dx}{|x-y|^{n+2\upgamma}}\, \geq\, 2^{-n-2\upgamma-2}\,r\mu\int_{B_1}v_k(x)\dx=2^{-n-2\upgamma-2}\,r\mu\,\|v_k\|_{L^1}\, .
$$
Hence the second term on the LHS of \eqref{EL2.1B} is at least $c\,r\mu\,\|v_k\|_{L^1}$. Choosing $\delta$, $\varepsilon_2$ and $\varepsilon_1$ small compared with $r\mu$, so that $C(\delta+\varepsilon_2)+2\varepsilon_1 \leq \frac{c}{2}\,r\mu$, and using Young's inequality, \eqref{EL2.1B} gives
\begin{equation}\label{EL2.1C}
[v_k]^2_{H^\upgamma(B_1)} \leq  C\delta^2|A_k|,\qquad \|v_k\|_{L^1} \leq  \frac{C\delta^2}{r\mu}|A_k| .
\end{equation}
Since $v_1 \geq\delta_1-\delta_2=\delta/4$ on $A_2$, the second inequality above gives $|A_2| \leq  C\delta/(r\mu)$, which can be made as small as we like by lowering $\delta$. $v_k$ is supported in $B_{3/4}$, so $[v_k]^2_{H^\upgamma(\Rn)} \leq [v_k]^2_{H^\upgamma(B_1)}+C\|v_k\|_{L^2}^2 \leq  C\delta^2|A_k|$. By the fractional Sobolev inequality 
(with $q=2n/(n-2\upgamma)$ if $n>2\upgamma$, any finite $q>2$ otherwise), and $v_k\ge2^{-k-1}\delta$ on $A_{k+1}$,
$$
\big(2^{-k-1}\delta\big)^2|A_{k+1}|^{2/q} \leq \|v_k\|_{L^q}^2\leq C\delta^2|A_k|,\qquad\Rightarrow\qquad |A_{k+1}|\leq C4^{kq/2}|A_k|^{q/2}.
$$
Since $q/2>1$ and $|A_2|$ is small, $|A_k|\to 0$, see \cite[Lemma 7.1]{Giu03} . Hence $w\le1-\delta$. In $B_{1/2}$, this is the claim.
\end{proof}

\begin{rem}[admissible parameters]\label{R2.1}
Proof of Lemma~\ref{L2.1} shows that for given $r,\mu$, there are $\delta^*,\varepsilon_1^*>0$ and $K_0^*\ge3$, depending only on $r,\mu,n,s,p$, such that Lemma \ref{L2.1} holds for \emph{every} triple $(\delta,\varepsilon_1,K_0)$ with
$$
\delta \leq \delta^*,\qquad\varepsilon_1 \leq \varepsilon_1^*,\qquad K_0 \geq K_0^* .
$$
\end{rem}

Note that $u(x+he)-u(x)\geq (1-r)h$ implies $-rh \leq (u(x+he)-e\cdot(x+he))-(u(x)-e\cdot x)\leq 0$, provided $[u]_{C^{0,1}(B_1)}\leq 1$. Thus, if the measure of the set in hypothesis (iii) of Lemma~\ref{L2.1}
is small enough, one would expect the oscillation of 
$u-e\cdot x$ would be controlled.
Our next result considers situation opposite to hypothesis (iii) of Lemma~\ref{L2.1} and provides a flatness estimate.
\begin{lem}\label{L2.4}
Suppose that $[u]_{C^{0,1}(B_1)}\leq 1$. Let $r,\mu\in(0,1)$ be given, $e$ be a unit vector and $h_0>0$. Assume that for every $0<h \leq  h_0$
$$
|\{x\in B_{1-h}:\, u(x+he)-u(x) \leq (1-r)h\}|<\mu .
$$
Then ${\rm osc}_{B_1}(u-e\cdot x)\leq C(\sqrt r+\mu)^{1/(n+1)}$, with $C$ depending only on $n$.
\end{lem}

\begin{proof}
The hypothesis remains true if $h_0$ is decreased, so we may take $h_0 \leq \frac{1}{8}$. Letting $\ell(x)=u(x)-e\cdot x$, we have $[\ell]_{C^{0,1}(B_1)} \leq  2$. Also, define $G_h=\{x\in B_{1-h}:\, u(x+he)-u(x)>(1-r)h\}$, and by our hypothesis $|B_{1-h}\setminus G_h|<\mu$ for $0<h \leq  h_0$. We write $\omega=\sqrt r+\mu$.

If $x\in G_h$ then $-rh<\ell(x+he)-\ell(x)\leq 0$, where the upper bound holds because $u$ is $1$-Lipschitz. For the other $x\in B_{1-h}$ we have $|\ell(x+he)-\ell(x)|\leq 2h$. Hence
$$
\int_{B_{1-h}}|\ell(x+he)-\ell(x)|\,\dx \leq \big(r|B_1|+2\mu\big)h\qquad \text{for}\;\; 0<h\leq h_0.
$$
Let $\upsilon\perp e$ be a unit vector, $0<t\leq \sqrt r\,h_0$ 
and $h=t/\sqrt r\leq h_0$. If $x\in G_h$ and $x+t\upsilon\in B_1$, then $u$ being $1$-Lipschitz in $B_1$,
$$
u(x+t\upsilon)\, \geq\, u(x+he)-|he-t\upsilon|\, >\, u(x)+(1-r)h-\sqrt{h^2+t^2}\, \geq\, u(x)-rh-\frac{t^2}{2h}=u(x)-\frac{3}{2}\sqrt r\,t .
$$
Also, if $x+t\upsilon\in G_h$, the same argument with the two points exchanged gives $u(x)>u(x+t\upsilon)-\tfrac32\sqrt r\,t$. Since $\ell(x+t\upsilon)-\ell(x)=u(x+t\upsilon)-u(x)$, we get the two pointwise bounds
\begin{equation}\label{EL2.4A}
|\ell(x+t\upsilon)-\ell(x)|\leq \frac{3}{2}\sqrt r\,t\quad\text{if }x,\,x+t\upsilon\in G_h,\qquad
|\ell(x+t\upsilon)-\ell(x)|\le2t\quad\text{if }x,\,x+t\upsilon\in B_1.
\end{equation}
Let
\begin{align*}
D&=\{x:\, x\in B_{1-h_0} \text{ and } x+t\upsilon\in B_{1-h_0}\},\\
D_1&=\{x\in D:\, x\in G_h \text{ and } x+t\upsilon\in G_h\},\qquad D_2=D\setminus D_1 .
\end{align*}
Since $h \leq  h_0$, we have $B_{1-h_0}\subset B_{1-h}$, hence for $x\in D$ both $x$ and $x+t\upsilon$ lie in $B_{1-h}$.
\begin{itemize}
\item On $D_1$ the first bound in \eqref{EL2.4A} applies, and $|D_1| \leq |B_{1-h_0}| \leq |B_1|$. Therefore
$$\int_{D_1}|\ell(x+t\upsilon)-\ell(x)|\dx \leq \frac{3}{2}\sqrt r\,t\,|B_1|.$$
\item If $x\in D_2$, then $x\notin G_h$ or $x+t\upsilon\notin G_h$. As both points lie in $B_{1-h}$, this means
$x\in Z$ or $x\in Z-t\upsilon$, where $Z=B_{1-h}\setminus G_h$. By hypothesis $|Z|<\mu$, and hence $|Z-t\upsilon|=|Z|$, giving us $|D_2|<2\mu$. On $D_2$ the second bound in \eqref{EL2.4A} applies, leading to
$\int_{D_2}|\ell(x+t\upsilon)-\ell(x)|\dx \leq 4 t\,\mu$.
\end{itemize}
Adding the two contributions,
$$
\int_{\{x:\, x,\,x+t\upsilon \in B_{1-h_0}\}}|\ell(x+t\upsilon)-\ell(x)|\dx\leq \big(\frac{3}{2}\sqrt r\,|B_1|+4\mu\big)t.
$$
Let $t_0=\sqrt r\,h_0 \leq  h_0$ and $|y| \leq  t_0$. Write $y=se+t\upsilon$ with $\upsilon\perp e$ a unit vector, $t\ge0$, and split $\ell(x+y)-\ell(x)=[\ell(x+t\upsilon+se)-\ell(x+t\upsilon)]+[\ell(x+t\upsilon)-\ell(x)]$. For $x\in B_{1-2h_0}$, since the three points $x$, $x+t\upsilon$, $x+y$ lie in $B_{1-h_0}$, from estimates above we obtain
$$
\int_{B_{1-2h_0}}|\ell(x+y)-\ell(x)|\dx \leq C\,\omega\,|y| .
$$
Denote by $\rho=1-2h_0\geq \frac{3}{4}$ as $h_0 \leq \frac{1}{8}$. Then 
the integration above reads
$$\int_{B_\rho}|\ell(x+y)-\ell(x)|\dx\leq C\omega|y| \qquad \text{for}\;\; |y| \leq  t_0.$$
Fix $z\in\Rn$, $z\neq0$, let $N=\lceil|z|/t_0\rceil$ and $y=z/N$, so $|y| \leq  t_0$ and $N|y|=|z|$. If $x$ and $x+z$ lie in $B_\rho$, so do all the points $x+ky$, $0 \leq  k \leq  N$, since they lie on the segment from $x$ to $x+z$. Telescoping,
$$
|\ell(x+z)-\ell(x)|\leq \sum_{k=0}^{N-1}|\ell(x+ky+y)-\ell(x+ky)| ,
$$
and in the $k$-th term the substitution $x\mapsto x+ky$ maps $\{x:\, x,\,x+z\in B_\rho\}$ into $B_\rho$. Therefore
$$
\int_{\{x:\, x,\,x+z\in B_\rho\}}|\ell(x+z)-\ell(x)|\dx \leq \sum_{k=0}^{N-1}\int_{B_\rho}|\ell(x+y)-\ell(x)|\dx \leq  N\,C\omega|y|=C\,\omega\,|z| .
$$
Now integrate in $z$. Substituting $x'=x+z$ in the inner integral, and noting that $x,x'\in B_\rho$ forces $|z|<2\rho\le2$,
\begin{align}\label{EL2.4B}
\iint_{B_\rho\times B_\rho}|\ell(x)-\ell(x')|\dx\,\dd x'
&=\int_{|z|<2}\Big(\int_{\{x:\, x,\,x+z\in B_\rho\}}|\ell(x+z)-\ell(x)|\dx\Big)\dz\nonumber
\\
& \leq  C\omega\int_{|z|<2}|z|\dz=C\omega .
\end{align}
Let $m=|B_\rho|^{-1}\int_{B_\rho}\ell(z)\dz$ be the mean of $\ell$ over $B_\rho$. For every $x\in B_\rho$,
$$
|\ell(x)-m| \leq \frac{1}{|B_\rho|}\int_{B_\rho}|\ell(x)-\ell(z)|\dz .
$$
Integrating in $x$ over $B_\rho$ and using \eqref{EL2.4B}, together with $|B_\rho|\geq |B_{3/4}|$, we obtain
$$
\int_{B_\rho}|\ell-m|\dx \leq \frac{1}{|B_\rho|}\iint_{B_\rho\times B_\rho}|\ell(x)-\ell(x')|\dx\,\dd x' \leq \frac{C\omega}{|B_{3/4}|}=C\omega .
$$
Define $M:=\max_{\overline{B_\rho}}|\ell-m|$. Then it is attained at some $x_1\in\overline{B_\rho}$  and
$$
M\leq {\rm osc}_{B_\rho}\ell\leq 2M .
$$
In particular, $M\leq 4$, because $\ell$ is $2$-Lipschitz and $B_\rho$ has diameter at most $2$. For $x\in B_\rho\cap B_{M/4}(x_1)$ we have $|\ell(x)-m| \geq M-2|x-x_1| \geq M/2$. This set has measure at least $cM^n$. Hence
$$
\frac{M}{2}\cdot cM^n \leq \int_{B_\rho}|\ell-m|\dx \leq  C\omega,\qquad\Rightarrow\qquad M \leq  C\omega^{1/(n+1)}\quad\text{and}\quad\operatorname{osc}_{B_\rho}\ell \leq 2 M \leq C\omega^{1/(n+1)} .
$$
Finally, every point of $B_1$ is within $2h_0$ of $B_\rho$ and $\ell$ is $2$-Lipschitz, so ${\rm osc}_{B_1}\ell 
\leq {\rm osc}_{B_\rho}\ell +8h_0\leq C\omega^{1/(n+1)}+8h_0$. Since $h_0$ may be taken arbitrarily small, the lemma follows.
\end{proof}

Combining Lemmas~\ref{L2.1} and ~\ref{L2.4} we get
\begin{cor}[dichotomy]\label{C2.5}
Let $r,\mu\in(0,1)$, and let $(\delta,\varepsilon_1,K_0)$ be a triple for which Lemma \ref{L2.1} holds with this pair $(r,\mu)$. By Remark \ref{R2.1} these are all triples with $\delta \leq \delta^*(r,\mu)$, $\varepsilon_1 \leq \varepsilon_1^*(r,\mu)$, $K_0 \geq K_0^*(r,\mu)$. Let $\varepsilon_\flat(r,\mu)=C_\flat (\sqrt r+\mu)^{1/(n+1)}$ be the quantity in Lemma \ref{L2.4}, where the constant $C_\flat$ depends only on $n$. Then every weak solution $u$ of $\fpLap u=g$ in $B_{2^{K_0+1}}$, satisfying hypotheses (i), (ii) and (iv) of Lemma \ref{L2.1}, satisfies one of the following:
\begin{enumerate}
\item[(a)] $[u]_{C^{0,1}(B_{1/2})} \leq  1-\delta$;
\item[(b)] there is a unit vector $e$ with $\operatorname{osc}_{B_1}(u-e\cdot x) \leq \varepsilon_\flat(r,\mu)$.
\end{enumerate}
In particular, given $\varepsilon_0\in(0,1]$, the choice
\begin{equation}\label{EC2.5A}
r=r(\varepsilon_0):=\Big(\frac{\varepsilon_0}{2C_\flat}\Big)^{2(n+1)},\qquad\mu=\mu(\varepsilon_0):=\Big(\frac{\varepsilon_0}{2C_\flat}\Big)^{n+1}
\end{equation}
gives $\varepsilon_\flat(r,\mu) \leq \varepsilon_0$, so that (b) reads $\operatorname{osc}_{B_1}(u-e\cdot x) \leq \varepsilon_0$.
\end{cor}

\begin{proof}
Let $h_*$ be the constant of Lemma \ref{L2.1}. Note that $[u]_{C^{0,1}(B_1)}\leq 1$ by hypothesis (i) with $l=0$.
 
Suppose first that for some unit vector $e$ there is $h_0>0$ such that hypothesis (iii), with the given $r$ and $\mu$, fails for every $0<h \leq  h_0$. Then $|\{x\in B_{1-h}:\, u(x+he)-u(x) \leq (1-r)h\}|<\mu$ for these $h$, and Lemma \ref{L2.4}, with the same $r$ and $\mu$, gives (b).
 
Otherwise, for every unit vector $e$ there is a sequence $h_j\to0$, $h_j \leq  h_*$, along which (iii) holds, and Lemma \ref{L2.1} gives $u(x+h_je)-u(x) \leq (1-\delta)h_j$ for all $x\in B_{1/2}$ and all $j$. Given $x\neq y$ in $B_{1/2}$, take $e=(y-x)/|y-x|$, $\ell=|y-x|$ and $N_j=\lfloor \ell/h_j\rfloor$. The points $x+kh_je$, $0 \leq  k \leq  N_j$, lie on the segment from $x$ to $y$, giving us
$$
u(y)-u(x) \leq  N_j(1-\delta)h_j+(\ell-N_jh_j) \leq (1-\delta)\ell+\delta h_j ,
$$
where the last step of length $\ell-N_jh_j<h_j$ is estimated by $[u]_{C^{0,1}(B_1)} \leq  1$. Letting $j\to\infty$ gives (a).
\end{proof}

\section{Gradient H\"older regularity in the non-degenerate case via Ishii-Lions method}\label{S-stage2}
In this section we consider the situation (b) in Corollary ~\ref{C2.5} and then show that the gradient of $u$ is close to the unit vector $e$, provided we choose $\varepsilon_0$ small enough. We treat $u$ as a viscosity solution in this section which is justified by the equivalence between weak and viscosity solution, see \cite{BM21,KKL19}. 
Recall that if $u$ is a viscosity subsolution of \eqref{E1.1} with $f$ continuous, and for some $x_0 \in B_2$ and $B_\delta(x_0) \subset B_2$, a test function $\phi \in C^2(B_\delta(x_0))$ touches $u$ from above at $x_0$ with $\nabla \phi(x_0) \neq 0$, then $(-\Delta_p)^s \phi_\delta (x_0) \leq f(x_0)$, where $\phi_\delta (x) := 1_{B_\delta(x_0)}(x) \phi(x) + 1_{B^c_\delta(x_0)}(x) u(x)$. A similar statement holds for viscosity supersolutions.
\begin{lem}\label{Lem 3.1}
Let $0<L \leq \frac{1}{4}$, $C_1 >0$. There exists $\varepsilon_0>0$ depending only on $L, C_1, n, s, p$ such that the following statement holds. Assume that $u$ is a viscosity solution to $\fpLap u=g$ in $B_1$, with $[u]_{C^{0,1}(B_1)} \leq 1$,$\norm{u}_{L^\infty(B_1)}\leq 1$, $[g]_{C^{0,1}(B_1)} \leq 1$ and $\tail_{p-1, sp+1} (u;0,1) \leq C_1$. Suppose for some $e \in S^{n-1}$, we have
\begin{equation}\label{E3.1}
\underset{x\in B_1}\osc (u(x) - e\cdot x) \leq \varepsilon_0,
\end{equation}
then the following holds
$$ [u(x) - e \cdot x ]_{C^{0,1}(B_{1/2})} \leq L.$$
\end{lem}
\begin{proof}
We use the Ishii-Lions method to the function $u(x) - e\cdot x$. For $x,y \in B_1$, define the following doubling function
$$\Phi (x,y) = u(x) - u(y) - e \cdot (x-y) - L \omega (|x-y|) - \kappa \varepsilon_0 \psi(x).$$
Here $\omega: [0,2] \to [0, \infty)$ is a strictly concave and Lipschitz modulus of continuity defined as 
$$\omega(t) = t + \frac{t}{20 \log(t/4)}.$$
Note that 
\begin{equation}\label{E3.2}
\omega'(t) = 1+ \frac{1}{20\log(t/4)} - \frac{1}{20 \log^2(t/4)} \in ({1}/{4}, 1) \quad \text{for } t\in (0,2].
\end{equation}
$\kappa$ is a large parameter to be fixed later and the function $\psi$ is a smooth cutoff functions satisfying $\psi(x) = \psi_0(x)^m$, where $\psi_0$ is a nonnegative smooth function equal to $0$ in $\bar B_{1/2}$ and strictly positive in $\bar B_1 \setminus \bar B_{1/2}$. This choice of $\psi$ ensures that
\begin{equation}\label{E3.3}
|\nabla \psi (x) | \leq C \psi(x)^{\frac{m-1}{m}} \quad \text{for all } x\in B_1.
\end{equation}
The exponent $m$ is a large positive integer to be fixed later.

It is enough to show that $\Phi(x,y) \leq 0$ for each $x,y \in B_1$. We argue by contradiction. Suppose there are $\xb, \yb$ such that
$$\Phi(\xb, \yb) = \sup\limits_{(x,y) \in \bar{B}_1 \times \bar{B}_1} \Phi(x,y) > 0.$$
Define $\ab := \xb - \yb$. By \eqref{E3.1} we have
$$L \omega (|\ab|) + \kappa \varepsilon_0 \psi(\xb) < u(\xb) - u(\yb) - e \cdot \ab \leq \varepsilon_0.$$
Since both the terms on the left hand side are nonnegative, we get
$$\kappa \psi(\bar x) \leq 1 \quad \text{and} \quad L\omega(|\ab|) \leq \varepsilon_0.$$
We choose $\kappa$, independent of $\varepsilon_0$, large enough so that $\xb \in B_{5/8}$. If we take $\varepsilon_0$ small enough depending on $L$, $|\ab|$ is small, in particular $|\xb - \yb| \leq 1/8$. And thus we can ensure that $\xb, \yb \in B_{3/4}$ for sufficiently small $\varepsilon_0$. Let us denote 
$$\phi(x,y) := e\cdot (x-y) + L\omega(|x-y|) +\kappa \varepsilon_0 \psi(x).$$
Note that 
$$x \mapsto u(x) - \phi(x, \yb) \text{ has a local maximum at } \xb, \text{ and}$$
$$y \mapsto u(y) + \phi(\xb, y) \text{ has a local minimum at } \yb.$$
For $\delta = \delta(\ab) := \frac{c_0 |\ab|}{\left| \log|\ab| \right|^q }$ for some appropriate exponent $q$ to be chosen later and a small universal constant $c_0$, we define the following test functions
$$
w_1(z)=\left\{\begin{array}{ll}
\phi(z, \ybar) + u(\xb) - \phi(\xb, \yb) & \text{if}\; z\in B_\delta(\bar x),
\\[2mm]
u(z) & \text{otherwise},
\end{array}
\right.
$$
and
$$
\quad
w_2(z)=\left\{\begin{array}{ll}
-\phi(\xbar, z)+ u(\yb) + \phi(\xb, \yb) & \text{if}\; z\in B_\delta(\bar y),
\\[2mm]
u(z) & \text{otherwise}.
\end{array}
\right. 
$$
By \eqref{E3.2} and \eqref{E3.3}, $\nabla_x \phi(\xb, \yb), \nabla_y \phi(\xb, \yb) \neq 0$ for $\varepsilon_0$ small. Thus, by the definition of viscosity solution,
$$(-\Delta_p)^s w_1(\xb) \leq g(\xb) \quad \text{and} \quad (-\Delta_p)^s w_2(\yb) \geq g(\yb).$$
At this point, we introduce the notation
$$\mathcal{L}[D]w(x) = {\rm PV} \int_D J_p (w(x) - w(x+z)) \frac{\dz}{|z|^{n+sp}}.$$
Let $ \delta_0(\ab) := \frac{c_0}{|\log(|\ab|)|}$ and recall $ \delta = \delta(\ab) = \frac{c_0|\ab|}{|\log(|\ab|)|^q}$ for some exponent $q$ and a small universal constant $c_0$ to be determined. We also define the following domains
$$\cone=\{z\in B_{|\abar|/2}\; :\; |\langle \abar, z\rangle|\geq \sqrt{1-\delta_0(\ab)^2} |\abar||z|\},
\quad \cD_1=B_{\delta(\ab)} \cap \cone^c, \quad \text{and}\quad \cD_2=B_{\frac{1}{16}}\setminus (\cD_1\cup\cone).$$
Using the Lipschitz regularity of $g$ and the above notations, we write
\begin{align}\label{E3.4}
&\underbrace{\mathcal{L}[\cone] w_1(\bar x)-\mathcal{L}[\cone] w_2(\bar y)}_{=I_1} + \underbrace{\mathcal{L}[\cD_1] w_1(\bar x)-\mathcal{L}[\cD_1] w_2(\bar y)}_{=I_2}  
\\
&\quad + 
 \underbrace{\mathcal{L}[\cD_2] w_1(\bar x)-\mathcal{L}[\cD_2] w_2(\bar y)}_{=I_3}\nonumber
+ \underbrace{\mathcal{L}[B^c_{\frac{1}{16}}] w_1(\bar x)-\mathcal{L}[ B^c_{\frac{1}{16}}] w_2(\bar y)}_{=I_4} 
   \leq  |\abar|.
\end{align}
Now, our goal is to estimate $I_1, I_2, I_3, I_4$ suitably so that \eqref{E3.4} leads to a contradiction for $|\ab|$ small enough, which is ensured by taking $\varepsilon_0$ small.

\noindent\underline{Estimation of $I_1$.} We only do the estimate concerning $w_1$, the argument for $w_2$ is similar. Define $\ell(z) := - \nabla_x \phi(\xb, \yb) \cdot z$. By symmetry of $\cone$, $\mathcal{L}[\cone] \ell(\xb) = 0$. We use the notation $\delta^2 f(x,z) := f(x) +\nabla f(x)\cdot z - f(x+z)$. For any $z\in \cone$, $\Phi(\xb +z, \yb) \leq \Phi(\xb, \yb)$ which implies that
$$u(\xb) - u(\xb+z)  \geq \phi(\xb, \yb) - \phi(\xb +z, \yb).$$
Using the monotonicity of $J_p$ we obtain,
\begin{align*}
\mathcal{L}[\cone] w_1(\xb) &\geq \mathcal{L}[\cone] \phi(\cdot, \yb) (\xb)
\\
&= \mathcal{L}[\cone] \phi(\cdot, \yb) (\xb) - \mathcal{L}[\cone] \ell(\xb)
\\
&\geq c_p \int_{\cone} \, (| \ell(z)| +  |\delta^2 \phi(\cdot, \yb) (\xb, z)|)^{p-2}  \delta^2 \phi(\cdot, \yb) (\xb, z) \frac{\dz}{|z|^{n+sp}}.
\end{align*}
where we have used \eqref{InqB} for the last inequality.
By \cite[Corollary 6.5]{GJS25}, for $z\in \cone$ we have
$$\delta^2 \phi(\cdot, \yb) (\xb, z) \geq \frac{cL}{|\ab| \log^2|\ab|} |z|^2$$
and 
$$| \ell(z)| +  |\delta^2 \phi(\cdot, \yb) (\xb, z)| \leq |z| |\nabla_x \phi(\xb, \yb)| + \frac{CL}{|\ab| \log^2|\ab|} |z|^2 \leq C|z|.$$
Since $p-2 <0$, we get
\begin{align*}
\mathcal{L}[\cone] w_1(\xb) &\geq \frac{cL}{|\ab| \log^2|\ab|} \int_{\cone} |z|^{p-sp-n} \dz.
\end{align*}
The estimates in \cite[Example 1]{BCCI12} give
$$\int_{\cone} |z|^{p-sp-n} \dz = \frac{{\rm Vol} (\cone)} {{\rm Vol} (B_{|\ab|/2})} \int_{B_{|\ab|/2}} |z|^{p-sp-n} \dz \geq \delta_0(\ab)^{n-1} |\ab|^{p-sp}$$
Similar calculations hold for $\mathcal{L}[\cone]w_2(\yb)$. Therefore,
$$I_1 \geq CL \delta_0(\ab)^{n-1} \frac{|\ab|^{p(1-s)-1}}{\log^2|\ab|}\geq CL  \frac{|\ab|^{p(1-s)-1}}{|\log|\ab||^{n+1}}$$ 

\noindent\underline{Estimation of $I_2$.} As before, we only do the calculations for the terms concerning $w_1$. From \cite[equation (6.14)]{GJS25}, for $z \in \cD_1$ we have
$$|\delta^2 \phi( \cdot, \yb) (\xb,z)| \leq CL \frac{|z|^2}{|\ab|}.$$
By \eqref{InqB} we obtain,
\begin{align*}
|\mathcal{L}[\cD_1] w_1(\xb)| &=  |\mathcal{L}[\cD_1] \phi(\cdot, \yb) (\xb) - \mathcal{L}[\cD_1] \ell(\xb)|
\\
&\leq C\int_{\cD_1} |\ell(z)|^{p-2}|\delta^2 \phi(\cdot, \yb) (\xb, z)|\frac{\dz}{|z|^{n+sp}}
\\
&\leq C \int_{B_{\delta(\bar a)}} |\ell(z)|^{p-2}|\delta^2 \phi(\cdot, \yb) (\xb, z)|\frac{\dz}{|z|^{n+sp}}
\\
&\leq CL \frac{|\nabla_x \phi(\xb, \yb)|^{p-2} }{|\ab|}
\int_{B_{\delta(\bar a)}} |e(\xb,\yb)\cdot z|^{p-2}\frac{\dz}{|z|^{n+sp-2}} \quad (\text{where}\; e(\xb,\yb)=\frac{\nabla_x \phi(\xb, \yb)}{|\nabla_x \phi(\xb, \yb)|})
\\
&\leq CL \frac{1}{|\ab|}\int_0^{\delta(\bar a)} r^{p-ps-1}\dr
\\
&\leq C L (\delta(\ab)/|\ab|)^{p-sp}|\ab|^{p(1-s)-1}.
\end{align*}
A similar estimate holds for $\mathcal{L}[\cD_1] w_2(\yb)$. Substituting $(\delta(\ab)/|\ab|)= \frac{c_0}{|\log(|\ab|)|^q}$ we have
$$I_2\geq - \frac{CL}{|\log|\ab||^{q(p-sp)}} |\ab|^{p(1-s)-1}.$$

Now, by choosing $q$ large enough so that $q(p-sp) >2(n+1) $ we have
\begin{equation}\label{Estim I1I2}
I_1 + I_2 \geq CL  \frac{|\ab|^{p(1-s)-1}}{|\log|\ab||^{n+1}}
\end{equation}
\noindent\underline{Estimation of $I_3$.} Let $\hat \delta = |\ab|^{1/2}$. Since $|\ab|$ is small, we have $\delta(\ab) < \hat \delta < \frac{1}{16}$. 
\begin{align*}
I_3 &= \underbrace{\mathcal{L}[\cD_2 \cap B_{\hat \delta}] w_1(\bar x)-\mathcal{L}[\cD_2 \cap B_{\hat \delta}] w_2(\bar y) }_{:=I_{3,1}}
\\
&\qquad +\underbrace{\mathcal{L}[\cD_2 \cap B_{\hat \delta}^c] w_1(\bar x)-\mathcal{L}[\cD_2 \cap B_{\hat \delta}^c] w_2(\bar y) }_{:=I_{3,2}}
\end{align*}
Since $\Phi(\xb, \yb)\geq \Phi(\xb+z, \yb+z)$, we have
$$(u(\xb) - u(\xb+z) ) - (u(\yb) - u(\yb+z) ) \geq \kappa\varepsilon_0 (\psi(\xb) -\psi(\xb+z))$$
Therefore, by monotonicity of $J_p$ and \eqref{InqA}, we have
\begin{align*}
I_{3,1} &\geq - 2(\kappa \varepsilon_0)^{p-1}\int_{\cD_2\cap B_{\hat \delta}}  |\psi(\xb+z) -\psi(\xb)| ^{p-1} \frac{\dz}{|z|^{n+sp}}
\\
&\geq - 2(\kappa \varepsilon_0)^{p-1}\int_{\cD_2\cap B_{\hat \delta}}  (|\nabla \psi(\xb)| |z| +C|z|^2) ^{p-1} \frac{\dz}{|z|^{n+sp}}
\\
&\geq - 2(\kappa \varepsilon_0)^{p-1} \left[ | \psi(\xb)|^{\frac{(p-1) (m-1)}{m}} \int_{\cD_2\cap B_{\hat \delta}}  |z|^{p-1-sp-n} \dz + \int_{\cD_2\cap B_{\hat \delta}}  |z|^{2(p-1)-sp-n} \dz \right]
\end{align*}
Since $\Phi(\xb, \yb) >0$, by Lipschitz regularity of $u$ we have $\psi(\xb) \leq \frac{2|\ab|}{\kappa \varepsilon_0}$. Therefore,
\begin{align*}
I_{3,1} &\geq - C \varepsilon_0^{\frac{p-1}{m}} | \ab|^{\frac{(p-1) (m-1)}{m}}\int_{\delta(\ab)}^{\hat \delta} r^{p-2-sp}\dr -  C \varepsilon_0^{p-1} \int_{\delta(\ab)}^{\hat \delta} r^{2(p-1)-sp-1}\dr 
\end{align*}
In the estimate below, $\epsilon$ is a small positive constant that depends on $s$
and $p$, and these estimate holds for all small $\ab$.
If $p-1-sp =0 $, 
$$| \ab|^{\frac{(p-1) (m-1)}{m}}\int_{\delta(\ab)}^{\hat \delta} r^{p-2-sp}\dr  \leq C|\ab|^{p-1-sp+\epsilon}.$$
If $p-1-sp >0 $, for $m$ large enough 
$$| \ab|^{\frac{(p-1) (m-1)}{m}}\int_{\delta(\ab)}^{\hat \delta} r^{p-2-sp}\dr \leq C|\ab|^{\frac{(p-1) (m-1)}{m} +\frac{p-1-sp}{2}} \leq C|\ab|^{p-1-sp+\epsilon}.$$
If $p-1-sp <0 $, 
$$| \ab|^{\frac{(p-1) (m-1)}{m}}\int_{\delta(\ab)}^{\hat \delta} r^{p-2-sp}\dr \leq C|\ab|^{\frac{(p-1) (m-1)}{m} +{p-1-sp}} \left( \frac{\delta(\ab)}{|\ab|} \right)^{p-1-sp}\leq C|\ab|^{p-1-sp+\epsilon}.$$
If $2(p-1) -sp =0$, then $p-1-sp<0$, implying
$$\int_{\delta(\ab)}^{\hat \delta} r^{2(p-1)-sp-1}\dr \leq
C |\ab|^{\frac{p-1}{2}}\int_{\delta(\ab)}^{\hat \delta} r^{(p-1)-sp-1} \dr \leq C |\ab|^{p-1 -sp +\epsilon}.$$
If $2(p-1) -sp >0$
$$\int_{\delta(\ab)}^{\hat \delta} r^{2(p-1)-sp-1}\dr \leq C |\ab|^{p-1 -sp +sp/2}.$$
If $2(p-1) -sp <0$
$$\int_{\delta(\ab)}^{\hat \delta} r^{2(p-1)-sp-1}\dr \leq C |\ab|^{p-1 -sp +(p-1)/2}.$$
Therefore, in view of all these cases, we have
\begin{equation}\label{I31}
I_{3,1} \geq -C \varepsilon_0^{\frac{p-1}{m}}|\ab|^{p-1-sp + \epsilon},
\end{equation}
for a $C$ dependent on $n,s,p$ and $\kappa$.
Using \eqref{InqA} and Lipschitz regularity of $u$, we obtain
\begin{align}\label{I32}
I_{3,2} &\geq - 2 \int_{\cD_2\cap B_{\hat \delta}^c}  |\ab| ^{p-1} \frac{\dz}{|z|^{n+sp}}\nonumber
\\
&\geq - C |\ab|^{p-1-\frac{sp}{2}}.
\end{align}
From \eqref{I31} and \eqref{I32} we have
\begin{equation}\label{Estim I3}
I_3\geq -C |\ab|^{p-1-sp+\epsilon},
\end{equation}
for some $\epsilon>0$.

\noindent\underline{Estimation of $I_4$.} Since $u$ is Lipschitz, by \cite[Lemma 3.4]{BS25},
$$|I_4| \leq C \max \{ |\ab|, |\ab|^{p-1} \}. $$
Since $p<2$ and $|\ab|$ is small, we obtain
\begin{equation}\label{Estim I4}
I_4 \geq -C|\ab|^{p-1},
\end{equation}
where the constant $C$ would depend on $C_1$.
Substituting the estimates from \eqref{Estim I1I2}, \eqref{Estim I3} and \eqref{Estim I4} in \eqref{E3.4} we obtain,
\begin{align*}
L  \frac{|\ab|^{p(1-s)-1}}{|\log|\ab||^{n+1}} \leq C\left[ |\ab| + |\ab|^{p-1-sp +\epsilon} + |\ab|^{p-1}\right]
\\
\Rightarrow L \leq C  |\log|\ab||^{n+1} [|\ab|^{2-p(1-s)} + |\ab|^{\epsilon} + |\ab|^{sp}].
\end{align*}
Since all the exponents of $|\ab|$ on the right hand side are positive, and as $\varepsilon_0\rightarrow 0$, $|\ab| \rightarrow 0$ and we get a contradiction. Hence, $\Phi(x,y) \leq 0$ for each $x,y \in B_1$, and since $\psi=0$ in $B_{1/2}$, 
$$\Vert u(x) - e \cdot x \Vert_{C^{0,1}(B_{1/2})} \leq L.$$
\end{proof}

\begin{prop}\label{Prop 3.2}
Let $C_1 >0 $, $u$ be a weak solution to $\fpLap u=g$ in $B_1$, with $[u ]_{C^{0,1}(B_{1})} \leq 1$, $\norm{u}_{L^\infty(B_1)}\leq 1$, $[g]_{C^{0,1}(B_1)}\leq 1$ and $\tail_{p-1, sp+1} (u;0, 1) \leq C_1$. Suppose for some $e \in S^{n-1}$,
\begin{equation}\label{EP3.2A}
[ u(x) - e \cdot x ]_{C^{0,1}(B_{1/2})} \leq \frac{1}{4}.
\end{equation}
Then there exists $\alpha_1 \in (0,1) $ and a constant $C$ depending on $n, s,p, C_1$ such that
$$|\nabla u(x) - \nabla u (y)| \leq C|x-y|^{\alpha_1} \quad \text{for all }  x,y \in B_{1/16}.$$
\end{prop}

We recall the following results from \cite[Theorem~1.5]{IS20}  which we use to prove Proposition \ref{Prop 3.2}. Similar results can also be found in  \cite{DK20,KS14}.

\begin{thm}\label{Th3.3}
Let $v: \Rn \to \R$ be a bounded weak solution of 
$${\rm PV}\int_{\Rn} \left(v(x) - v(y)\right) K(x,y)\, \dy = f(x) \quad \text{for } x\in B_1,$$
where $f$ is a bounded function in $B_1$. Assume that there are $\upgamma >0$, $M, \lambda_0 >0$ such that for every $x_0 \in B_1$, the following assumptions on the kernel are satisfied.
\begin{enumerate}
\item[(A1)] $K(x,y) = K(y,x),$

\item[(A2)]$ \int_{\Rn \setminus B_r(x_0)}  K(x_0, y) \dy\leq M r^{-2\upgamma },$

\item[(A3)]$K(x,y) \geq \dfrac{\lambda_0}{|x-y|^{n+2\upgamma}}$.
\end{enumerate}
Then there exist positive constants $\alpha$ and $C$ depending on $M, \lambda_0, \upgamma$ and $n$ such that
$$[v]_{C^\alpha (B_{1/2})} \leq C(\Vert v \Vert_{L^\infty (\Rn)}  +  \Vert f \Vert_{L^\infty (B_1)}) .$$
\end{thm}
The next theorem from \cite[Chapter 1, (H6)]{FRRO22} gives the characterization of the $C^{1,\alpha}$ space in terms of second difference of a function.
\begin{thm}\label{Th3.4}
Suppose $\alpha \in (0,1)$, $\Vert u \Vert_{L^{\infty}(B_1)} \leq C_\circ $ and
$$\sup\limits_{x\in B_1, x \pm h \in \bar B_1}\dfrac{|u(x+h) + u(x-h) -2u(x)|}{|h|^{1+\alpha}} \leq C_\circ. $$
Then, $u \in C^{1, \alpha} (\bar B_1)$ and $\Vert u \Vert_{C^{1, \alpha} (\bar B_1)} \leq C C_\circ $ for some $C$ depending only on $n, \alpha$. 
\end{thm}
Now we give the proof of Proposition \ref{Prop 3.2}.
\begin{proof}[Proof of Proposition \ref{Prop 3.2}]
Let $\eta$ be a smooth cutoff function with $\eta=1$ in $B_{3/8}$ and $\eta =0$ outside $B_{1/2}$. Consider a direction $\sigma \in S^{n-1}$ and for $h \in  (0, \frac{1}{16})$ define
$$u_h(x) := u(x+ \sigma h), \quad \text{and} \quad v(x) =  \left( u_h(x) - u(x)  \right) \eta(x).$$
Since $[u ]_{C^{0,1}(B_1)} \leq 1$,  $\Vert v \Vert_{L^{\infty}(\Rn)} \leq h$. Let $x \in B_{1/8}$, then 
$$\fpLap u_h(x)=g(x+\sigma h), \quad \text{and} \quad  \fpLap u(x)=g(x),$$
in the weak sense. Subtracting the two equations above we obtain
\begin{align*}
\int_{\Rn} [J_p(u_h(x) - u_h(y)) - J_p(u(x) - u(y))] \frac{ \dy}{|x-y|^{n+sp}} 
&= (g(x+\sigma h) - g(x))
\\
& \leq C|h|.
\end{align*}
Using $J_p(a) - J_p(b) = (p-1) \int_0^1 |b+ t(a-b)|^{p-2} (a-b)\, \dt$ and the notation $\mathcal{L}[D]w(x) = {\rm pv} \int_D J_p (w(x) - w(x+z)) \frac{\dz}{|z|^{n+sp}}$, we have
\begin{align*}
&{\rm pv}\int\limits_{\{y\in \Rn, |x-y|\leq 1/4\}} \left[ (u_h(x) - u(x)) - (u_h(y) - u(y)) \right] K_{u, u_h}(x,y)  \dy 
\\
&\quad \leq C|h| +\mathcal{L}[B_{1/4}^c]u(x)-\mathcal{L}[B_{1/4}^c]u_h(x)
\\
&\quad \leq C|h| + \mathcal{L}[B_{1/4}^c]u(x)-\mathcal{L}[B_{1/4}^c]u(x+\sigma h)
\\
&\quad \leq C|h| + C \max \{ |h|, |h|^{p-1} \}
\\
&\quad \leq C|h|^{p-1},
\end{align*}
where 
$$K_{u, u_h}(x,y) := \frac{p-1}{|x-y|^{n+sp}} \int_0^1 |u(x) - u(y) + t \big( (u_h(x) - u(x)) - (u_h(y) - u(y)) \big)|^{p-2} \dt, $$
and the third inequality follows from \cite[Lemma 3.4]{BS25}.

Now we modify the kernel as follows. Define
$$K(x,y) :=
\begin{cases}
K_{u, u_h}(x,y)& \text{ if } |x-y| \leq 1/4, x,y\in B_{3/8},
\\[2mm]
(p-1)2^{p-2}|x-y|^{-n-2\upgamma} &\text{ otherwise },
\end{cases}$$
with $2\upgamma=2-p(1-s)$.
Then, since $v(x) = u_h(x) - u(x)$ for $x\in B_{3/8}$, in $B_{1/8}$ we have
\begin{align*}
&\int\limits_{ \Rn} (v(x) - v(y)) K(x,y)  \dy 
\\
&\leq C|h|^{p-1} + 4\Vert v \Vert_{L^\infty(\Rn)} \int_{B_{1/4}^c} K(x, x+z) \dz
\\
&\leq C|h|^{p-1} + C|h|
\\
&\leq C|h|^{p-1}, 
\end{align*}
where we have used $\Vert v \Vert_{L^{\infty}(\Rn)} \leq h$. Summarizing the above calculations we get
$$\int_{ \Rn} (v(x) - v(y)) K(x,y)  \dy=\mathcal{H}(x)\quad \text{in}\; B_{1/8},$$
where $|\mathcal{H}|\leq Ch^{p-1}$ in $B_{1/8}$.

Now we show that the kernel $K$ satisfies the hypotheses of Theorem \ref{Th3.3}. Clearly, $K$ is symmetric, so $(A1)$ holds.

 If $x,y \in B_{3/8}$ and $|x-y|\leq \frac{1}{4}$, by Lipschitz regularity of $u$ in $B_1$, we have $K_{u, u_h} \geq C |x-y|^{-n-2\upgamma}$. Thus $(A3)$ holds for $\upgamma$. 

Let $x_0 \in B_{1/8}$. By \eqref{EP3.2A}, if $y, y+te \in B_{1/2}$ for some $t>0$, 
\begin{equation}\label{E3.10}
u(y+te) - u(y) \geq t-t/4 \geq 3t/4.
\end{equation}
Using \eqref{InqB} we also have, for $|z|<\frac{1}{4}$,
\begin{equation}\label{E3.11}
K_{u,u_h}(x_0, x_0+z) \leq C \frac{|u(x_0) - u(x_0 +z)|^{p-2}}{|z|^{n+sp}}.
\end{equation}
We first show that, for $0< r \leq 1/4$,
\begin{equation}\label{E3.12}
\int_{B_r}|u(x_0)-u(x_0+z)|^{p-2} \dz \leq  Cr^{n+p-2}.
\end{equation}
Let $z=z'+te$, where $z'\perp e$, $|z'|<r$, $|t|<T=(r^2-|z'|^2)^{1/2}$, and let $\tilde{g}(t)=u(x_0+z'+te)-u(x_0)$.
Since all the points involved lie in $B_{3/8}$, by \eqref{E3.10} 
$\tilde{g}(t_2)-\tilde{g}(t_1)\geq \frac{3}{4}(t_2-t_1)$ for $t_1<t_2$. 
Hence there exists $t^* \in [-T,T]$ with $|\tilde{g}(t)|\geq \frac{3}{4} |t-t^*|$.
If $\tilde{g}$ vanishes in $(-T,T)$, $t^*$ is its zero. If $\tilde{g}>0$ we take $t^*=-T$, and if $\tilde{g}<0$ take $t^*=T$. Since $p-2>-1$,
$$
\int_{-T}^T|\tilde g(t)|^{p-2} \dt \leq C \int_{-T}^T|t-t^*|^{p-2} \dt \leq \frac{C}{p-1} r^{p-1},
$$
uniformly in $z'$. Integrating over $z'$ gives \eqref{E3.12}. 

If $r >\frac{1}{4}$, $(A2)$ follows directly from the definition of $K$. Let $0<r \leq \frac{1}{4}$. By \eqref{E3.11} and \eqref{E3.12},
$$\int\limits_{2^j r \leq |z| < \min \{2^{j+1}r,\frac{1}{4} \}} K(x_0, x_0+z)\dz \leq C(2^jr)^{-n-sp}(2^{j+1}r)^{n+p-2}\leq C(2^j r)^{-2\upgamma},$$
and on $|z| \geq \frac{1}{4}$ the kernel is $C|z|^{-n-2\upgamma}$. Summing over $j=0,1, \dots$ we get,
$$\int_{\Rn\setminus B_r}K(x_0, x_0+z) \dz \leq Cr^{-2\upgamma}.$$

Fix $x_0 \in B_{1/16}$ and let $\rho \in (0, \frac{1}{16}]$. The conditions of Theorem \ref{Th3.3} are also satisfied by the scaled kernel $\tilde K (x,y) = \rho^{n+ 2\upgamma} K(x_0 + \rho x, x_0 + \rho y)$ . Let $v_\rho(x) := v(x_0 + \rho x)$. For $x\in B_1$,
\begin{align*}
&\int_{\Rn} \big( v_\rho(x) - v_\rho(y))  \big) \tilde K (x,y) \dy 
= \rho^{2\upgamma} \mathcal{H}(x_0+\rho x),
\end{align*}
in the weak sense.
Let $x,y \in B_{\rho/2}(x_0)$, then $\frac{x- x_0}{\rho},\frac{y- x_0}{\rho} \in B_{1/2}$. By Theorem \ref{Th3.3},
$$|v(x) - v(y)| = |v_\rho(\frac{x- x_0}{\rho} ) - v_\rho(\frac{y- x_0}{\rho})| \leq C\left| \frac{x-y}{\rho} \right|^{\alpha} \left( |h| + \rho^{2\upgamma}|h|^{p-1} \right).$$
Let $\rho = h^{\frac{2-p}{2\upgamma}}$, $x=x_0$ and $y = x_0 - \sigma h$. We can take
$h$ small enough so that $\rho\leq \frac{1}{16}$.
Since $2 \upgamma = 2- p(1-s)$, we obtain
$$|u(x_0 + \sigma h) + u(x_0 - \sigma h) - 2 u(x_0)| \leq C |h|^{1+ \alpha\frac{sp}{2-p(1-s)}}.$$
Since choice of $x_0 \in B_{1/16}$ is arbitrary, by Theorem \ref{Th3.4}, $\nabla u \in C^{\alpha_1}(B_{1/16})$ for $\alpha_1 = \alpha \frac{sp}{2-p(1-s)}$.
\end{proof}

\section{Proof of Theorem~\ref{T1.1}}\label{S-Theorem 1.1}
Theorem~\ref{T1.1} will follow from the following result, after a suitable scaling argument.
\begin{thm}\label{T4.1}
Let $s\in(0,1)$ and $1<p<2$. There are $\alpha\in(0,1)$ and $C$, depending only on $n,s,p$, such that the following holds.  Let $u\in W^{s,p}_{\rm loc}(B_2)\cap L^{p-1}_{sp}(\Rn)$ be a local weak solution of $\fpLap u=f$ in $B_2$, $f\in C^{0,1}(B_2)$, with
\begin{equation}\label{ET4.1A}
[u]_{C^{0,1}(B_1)}\leq 1,\qquad\|u\|_{L^\infty(B_2)} \leq  1,\qquad\tail_{p-1,sp+1}(u;0, 1) \leq  1,\qquad[f]_{C^{0,1}(B_1)}\leq 1 .
\end{equation}
Then $u$ is differentiable at every point of $B_{1/2}$ and
$$
|\grad u(x)-\grad u(y)| \leq  C|x-y|^\alpha\qquad\text{for all }x,y\in B_{1/2}.
$$
\end{thm}

\subsection{Choice of the constants}\label{ss:const}
We begin by describing the constants involved in our proof of Theorem~
\ref{T4.1} and their dependence on other parameters. More precisely,
each constant depends only on $n,s,p$ and on the constants fixed before it.
\begin{enumerate}
\item[(C1)] $\delta_0\in(0,\frac{1}{3}]$ is the constant of Lemma \ref{L2.3}, which was fixed in such a way that for $\delta \leq \delta_0$ and $2^{-\alpha_0}=1-\delta$ we have $\alpha_0(p-1) \leq \upgamma$. Consequently
\begin{equation}\label{E4.2}
\theta:=(1-\delta)^{-(p-1)}\,2^{-2\gamma}=2^{\alpha_0(p-1)-2\gamma}\leq 2^{-\gamma}<1\qquad\text{for all }\delta \leq \delta_0 .
\end{equation}
\item[(C2)] $C_*:=|S^{n-1}|\,2^{2\upgamma}/(2\upgamma)$, and the tail constants $C_1^*$, $C_1^{**}$ defined by
$$
(C_1^*)^{p-1}=\frac{C_*}{2^\upgamma-1}+1,\qquad(C_1^{**})^{p-1}=2^{-2\upgamma}\big(C_*+(C_1^*)^{p-1}\big).
$$
\item[(C3)] $\varepsilon_0\in(0,1]$ is given by Lemma~\ref{Lem 3.1} with $L=\frac{1}{4}$ and $C_1=C_1^*$.
\item[(C4)] The pair $(r,\mu)$ is fixed by \eqref{EC2.5A} with the 
$\varepsilon_0$ of (C3), that is,
$$
r=\Big(\frac{\varepsilon_0}{2C_\flat}\Big)^{2(n+1)},\qquad\mu=\Big(\frac{\varepsilon_0}{2C_\flat}\Big)^{n+1},\qquad\text{so that}\quad\varepsilon_\flat(r,\mu) \leq \varepsilon_0 .
$$
In what follows, $r$ and $\mu$ always denote these two numbers, which depend only on $n,s,p$. Subsequently, constants $\delta^*=\delta^*(r,\mu)$, $\varepsilon_1^*=\varepsilon_1^*(r,\mu)$, $K_0^*=K_0^*(r,\mu)$ are set according to Remark \ref{R2.1}. We fix
$$
\delta=\min\{\delta^*,\delta_0\},\qquad\varepsilon_1=\min\{\varepsilon_1^*,1\},\qquad2^{-\alpha_0}=1-\delta .
$$
\item[(C5)] $K_0 \geq K_0^*$ is chosen so large that, with the constant $C_\xi$ of \eqref{E4.7} below,
\begin{equation}\label{E4.3}
\frac{C_*\,2^{-\upgamma(K_0+1)}}{1-2^{-\upgamma}} \leq (1-2^{-\upgamma})\,\varepsilon_1^{p-1}\qquad\text{and}\qquad C_\xi\,2^{-2\upgamma(K_0+1)} \leq \varepsilon_1^{p-1} .
\end{equation}
and, also
\begin{equation}\label{E4.4}
2^{-2\upgamma(K_0+1)} \leq \varepsilon_1 .
\end{equation}
\item[(C6)] $\alpha_1$ and $C_3$ are the exponent and the constant of Proposition~\ref{Prop 3.2} with $C_1=C_1^{**}$, and we set
$$
\alpha=\min\{\alpha_0,\alpha_1\} .
$$
\end{enumerate}

\subsection{Rescaling and validation of hypothesis}
For a function $w$ and an integer $m\geq 0$, we define
$$
w_m(x)=(1-\delta)^{-m}\,2^m\,w(2^{-m}x)\quad x\in\Rn.
$$
We show that the hypotheses in Lemma~\ref{L2.1} are stable under this scaling.
\begin{lem}\label{L4.2}
Let $w$ be a weak solution of $\fpLap w=g$ in $B_{2^{K_0+1}}$ with
$$
w(0)=0,\qquad[w]_{C^{0,1}(B_{2^{K_0}})}\le1,\qquad \tail_{p-1,sp+1}(w;0,2^{K_0})\leq \varepsilon_1,\qquad[g]_{C^{0,1}(B_2)}\leq \varepsilon_1 ,
$$
and let $m \geq 0$ be an integer such that
\begin{equation}\label{EL4.2A}
[w]_{C^{0, 1}(B_{2^{-j}})} \leq  (1-\delta)^j \qquad\text{for}\; j=0,1,\dots,m.
\end{equation}
Then the following hold.
\begin{enumerate}
\item[(i)] $w_m(0)=0$, and $w_m$ is a weak solution to $\fpLap w_m=g_m$ in $B_{2^{K_0+1}}$, where
$$
g_m(x)=(1-\delta)^{-m(p-1)}\,2^{m(p-1-sp)}\,g(2^{-m}x)\qquad\text{and}\qquad[g_m]_{C^{0,1}(B_2)}\leq \theta^m\,\varepsilon_1\leq \varepsilon_1 ;
$$
and $\theta$ is given by \eqref{E4.2}.
\item[(ii)] $[w_m]_{C^{0,1}(B_{2^j})} \leq (1-\delta)^{-j}$ for $j=0,1,\dots,K_0+m$; in particular $[w_m]_{C^{0,1}(B_1)}\leq 1$;
\item[(iii)] $\tail_{p-1,sp+1}(w_m;0,2^{K_0}) \leq \varepsilon_1$;
\item[(iv)] $\tail_{p-1,sp+1}(w_m;0,1) \leq  C_1^*$.
\end{enumerate}
In particular, $w_m$ satisfies hypotheses (i), (ii) and (iv) of Lemma \ref{L2.1}.
\end{lem}
\begin{proof}
Consider $\lambda,\tau>0$, $c\in\R$, $x_0\in\Rn$. If $u$ is a weak solution of $\fpLap u=f$ in $\Omega$, then $v(x):=\lambda u(x_0+\tau x)+c$ is a weak solution of $\fpLap v=\tilde{f}$ in $\tau^{-1}(\Omega-x_0)$, where
\begin{equation}\label{scale}
\tilde{f}(x)=\lambda^{p-1}\tau^{sp}f(x_0+\tau x),\qquad [\tilde f]_{C^{0, 1}(B_\rho)}=\lambda^{p-1}\,\tau^{sp+1}\,[f]_{C^{0,1}(B_{\tau\rho}(x_0))}.
\end{equation}
Applying \eqref{scale} with $\lambda=(1-\delta)^{-m}2^m$, $\tau=2^{-m}$, $x_0=0$ and $c=0$, we see that $w_m$ is a weak solution in $B_{2^{m+K_0+1}}\supset B_{2^{K_0+1}}$ with right-hand side $g_m(x)=\lambda^{p-1}\tau^{sp}g(\tau x)$, which is the formula in (i), and
$$
[g_m]_{C^{0,1}(B_2)}=(1-\delta)^{-m(p-1)}\,2^{m(p-1)}\,2^{-m(sp+1)}\,[g]_{C^{0,1}(B_{2^{1-m}})}=\theta^m\,[g]_{C^{0,1}(B_{2^{1-m}})} \leq \theta^m\,\varepsilon_1,
$$
using $(p-1)-(sp+1)=-2\upgamma$ and $\theta=(1-\delta)^{-(p-1)}2^{-2\upgamma}<1$. This proves (i).
 
(ii) By the definition of $w_m$, $[w_m]_{C^{0,1}(B_{2^j})}=(1-\delta)^{-m}[w]_{C^{0,1}(B_{2^{j-m}})}$. If $j \leq  m$, then from \eqref{EL4.2A} we get $[w]_{C^{0,1}(B_{2^{j-m}})} \leq (1-\delta)^{m-j}$, giving us $[w_m]_{C^{0,1}(B_{2^j})} \leq (1-\delta)^{-j}$. If $m<j \leq  K_0+m$, we have $B_{2^{j-m}}\subset B_{2^{K_0}}$, and therefore $[w]_{C^{0,1}(B_{2^{j-m}})} \leq  1$. This gives $[w_m]_{C^{0,1}(B_{2^j})} \leq (1-\delta)^{-m} \leq (1-\delta)^{-j}$.
 
(iii) and (iv). By (ii) and $w_m(0)=0$, $|w_m(y)| \leq (1-\delta)^{-j}|y|$ for $2^{j-1} \leq |y|<2^j$, $1 \leq  j \leq  K_0+m$. Since $p-1-(n+sp+1)=-n-2\upgamma$,
\begin{align*}
\int_{2^{j-1} \leq |y|<2^j}\frac{|w_m(y)|^{p-1}}{|y|^{n+sp+1}}\dy
& \leq (1-\delta)^{-j(p-1)}\,|S^{n-1}|\int_{2^{j-1}}^{2^j}t^{-2\upgamma-1}\dt\\
& \leq  C_*\,(1-\delta)^{-j(p-1)}\,2^{-2\upgamma j}=C_*\,\theta^j .
\end{align*}
For the region $|y|\ge2^{K_0+m}$ we change variables $y=2^m y'$:
\begin{align*}
\int_{|y| \geq 2^{K_0+m}}\frac{|w_m(y)|^{p-1}}{|y|^{n+sp+1}}\dy
&=(1-\delta)^{-m(p-1)}\,2^{m(p-1)}\,2^{mn}\,2^{-m(n+sp+1)}\int_{|y'|\ge2^{K_0}}\frac{|w(y')|^{p-1}}{|y'|^{n+sp+1}}\dd y'
\\
&=\theta^m\,(\tail_{p-1,sp+1}(w;0,2^{K_0}))^{p-1},
\end{align*}
using $(p-1)+n-(n+sp+1)=-2\upgamma$. Summing over $K_0<j \leq  K_0+m$ and using $\theta\le2^{-\upgamma}$, we conclude
$$
(\tail_{p-1,sp+1}(w_m;0,2^{K_0}))^{p-1} \leq  C_*\sum_{j>K_0}\theta^j+\theta^m\varepsilon_1^{p-1} \leq \frac{C_*\,2^{-\gamma(K_0+1)}}{1-2^{-\upgamma}}+\theta^m\varepsilon_1^{p-1} .
$$
If $m=0$, the sum is empty and the right-hand side is $\varepsilon_1^{p-1}$. If $m\ge1$, the first condition in \eqref{E4.3} and 
$\theta^m\leq 2^{-\upgamma}$ give at most $(1-2^{-\upgamma})\varepsilon_1^{p-1}+2^{-\upgamma}\varepsilon_1^{p-1}=\varepsilon_1^{p-1}$. This proves (iii). For (iv), add the annuli $1 \leq  j \leq  K_0$:
$$
(\tail_{p-1,sp+1}(w_m;0,1))^{p-1} \leq  C_*\sum_{j\ge1}\theta^j+(\tail_{p-1,sp+1}(w_m;0,2^{K_0}))^{p-1} \leq \frac{C_*}{2^\upgamma-1}+\varepsilon_1^{p-1} \leq (C_1^*)^{p-1} .
$$
\end{proof}

\subsection{Proof of Theorem~\ref{T4.1}}
Let $u$ be as in Theorem \ref{T4.1} and fix a point $x_0\in B_{1/2}$. Define
$$
\varrho_m=2^{-K_0-1-m}\quad(m\ge0),\qquad w(x)=2^{K_0+1}\big[u(x_0+2^{-K_0-1}x)-u(x_0)\big] .
$$
We first check that $w$ satisfies the hypotheses of Lemma~\ref{L4.2}.
Applying \eqref{scale} with $\lambda=2^{K_0+1}$ and $\tau=2^{-K_0-1}$, 
it is easily seen that $w$ is a weak solution in $B_{2^{K_0+1}}$  
of $\fpLap w=g$ with $g(x):=2^{(K_0+1)(p-1-sp)}f(x_0+2^{-K_0-1}x)$, and
$$
[g]_{C^{0,1}(B_2)}=2^{-2\upgamma(K_0+1)}\,[f]_{C^{0,1}(B_{2^{-K_0}}(x_0))}\leq 2^{-2\upgamma(K_0+1)}\leq \varepsilon_1,
$$
using \eqref{ET4.1A} and \eqref{E4.4}. Moreover, $w(0)=0$, and $[w]_{C^{0,1}(B_{2^{K_0}})}=[u]_{C^{0,1}(B_{1/2}(x_0))}\leq 1$. In particular, $\norm{w}_{L^\infty(B_1)}\leq 1$.
For the tail, the change of variables $y=2^{K_0+1}y'$ gives, as in the proof of Lemma \ref{L4.2},
$$
\left(\tail_{p-1,sp+1}(w;0,2^{K_0})\right)^{p-1}=2^{-2\upgamma(K_0+1)}\,\xi,\qquad \xi:=\int_{|y'|\ge1/2}\frac{|u(x_0+y')-u(x_0)|^{p-1}}{|y'|^{n+sp+1}}\dd y' .
$$
Letting $\zeta=x_0+y'$, note that if $\zeta\in B_1$, then $|u(\zeta)-u(x_0)| \leq |y'|$ and the integrand is at most $|y'|^{-n-2\upgamma}$. 
If $\zeta\notin B_1$, then $|y'| \geq|\zeta|-\frac{1}{2}\geq \frac{1}{2}|\zeta|$ and $|u(\zeta)-u(x_0)|^{p-1}\leq |u(\zeta)|^{p-1}+1$. Using \eqref{ET4.1A},
\begin{align}\label{E4.7}
\xi & \leq \int_{|y'|\ge1/2}\frac{\dd y'}{|y'|^{n+2\upgamma}}+2^{n+sp+1}\int_{|\zeta|\ge1}\frac{|u(\zeta)|^{p-1}+1}{|\zeta|^{n+sp+1}}\dd\zeta\nonumber
\\
& \leq  C_*+2^{n+sp+1}\Big(1+\frac{|S^{n-1}|}{sp+1}\Big)=:C_\xi .
\end{align}
By the second condition in \eqref{E4.3}, $\tail_{p-1,sp+1}(w;0,2^{K_0}) \leq \varepsilon_1$.

Now we define the {\it stopping index} from \cite{GJS25}. Let
$$
N=N(x_0)=\sup\big\{m\geq 0:\, [u]_{C^{0,1}(B_{\varrho_j}(x_0))} \leq (1-\delta)^j\, \text{ for all }0 \leq  j \leq  m\big\}\, \in\{0,1,2,\dots\}\cup\{\infty\} .
$$
The set is non-empty, since, by \eqref{ET4.1A}, $[u]_{C^{0,1}(B_{\varrho_0}(x_0))}\leq 1$. Since $[w]_{C^{0, 1}(B_{2^{-m}})}=[u]_{C^{0, 1}(B_{\varrho_m}(x_0))}$, 
from the definition we get
\begin{equation}\label{E4.8}
[u]_{C^{0,1}(B_{\varrho_j}(x_0))}\leq (1-\delta)^j=(2^{K_0+1}\varrho_j)^{\alpha_0}\qquad\text{for every integer }0 \leq  j \leq  N ,
\end{equation}
that is, \eqref{EL4.2A} holds for every finite $j \leq  N$; and, if $N<\infty$,
\begin{equation}\label{E4.9}
[u]_{C^{0,1}(B_{\varrho_{N+1}}(x_0))}>(1-\delta)^{N+1},\qquad\text{equivalently}\qquad[w_N]_{C^{0,1}(B_{1/2})}>1-\delta.
\end{equation}

\begin{lem}\label{L4.3}
Let $x_0\in B_{1/2}$ and $N=N(x_0)$ be defined as above.
\begin{enumerate}
\item[(a)] If $N=\infty$, then $u$ is differentiable at $x_0$ and $\grad u(x_0)=0$.
\item[(b)] If $N<\infty$, then $u\in C^1(B_{\varrho_N/32}(x_0))$ and
$$
|\nabla u(y)-\nabla u(y')| \leq  C_L\,|y-y'|^\alpha\qquad\text{for all }y,y'\in B_{\varrho_N/32}(x_0),\qquad C_L=2^{\alpha_1+(K_0+1)\alpha_0}\,C_3 .
$$
\end{enumerate}
\end{lem}

\begin{proof}
Using \eqref{E4.8}, $|u(x)-u(x_0)|\leq (1-\delta)^j |x-x_0|$, whenever $|x-x_0|<\varrho_j$, for every $j$. Hence $|u(x)-u(x_0)|/|x-x_0|\to 0$ as $x\to x_0$. Hence $\grad u(x_0)=0$, proving (a).
 
Now we consider (b). By \eqref{E4.9} and Lemma \ref{L4.2} with $m=N$, the function $w_N$ satisfies hypotheses (i), (ii) and (iv) of Lemma~\ref{L2.1}. We apply Corollary \ref{C2.5} with the pair $(r,\mu)$ of (C4) and the triple $(\delta,\varepsilon_1,K_0)$ of (C4)--(C5). In view of \eqref{E4.9}, alternative (a) of Corollary ~\ref{C2.5} fails for $w_N$. Therefore alternative (b) holds, that is,  there is a unit vector $e$ with
$$
{\rm osc}_{B_1}(w_N-e\cdot x) \leq \varepsilon_\flat(r,\mu) \leq \varepsilon_0,
$$
the second inequality follows from the choice of $(r,\mu)$ in (C4).

By Lemma~\ref{L4.2}, $w_N$ is a weak solution in $B_{2^{K_0+1}}\supset B_2$ of $(-\Delta_p)^sw_N=g_N$ with $[g_N]_{C^{0,1}(B_1)} \leq \varepsilon_1\le1$, $[w_N]_{C^{0,1}(B_1)}\le1$ (implying $\norm{w_N}_{L^\infty(B_1)}\leq 1$ as $w_N(0)=0$) and $\tail_{p-1,sp+1}(w_N;0,1) \leq  C_1^*$. By the choice (C3) of $\varepsilon_0$, Lemma~\ref{Lem 3.1} gives
$$
[w_N-e\cdot x]_{C^{0,1}(B_{1/2})}\leq \frac{1}{4} .
$$
We define $\tilde w(x)=2\,w_N(x/2)$. Using \eqref{scale} 
we note that  $\fpLap\tilde w=\tilde g$ in $B_2$ with $\tilde g(x)=2^{p-1-sp}g_N(x/2)$ and $[\tilde g]_{C^{0,1}(B_1)}=2^{-2\upgamma}[g_N]_{C^{0,1}(B_{1/2})} \leq \varepsilon_1$. Moreover, $[\tilde w]_{C^{0,1}(B_1)}=[w_N]_{C^{0,1}(B_{1/2})}\leq 1$, and $[\tilde w-e\cdot x]_{C^{0,1}(B_1)}=[w_N-e\cdot x]_{C^{0,1}(B_{1/2})} \leq \frac{1}{4}$. For the tail, substitute $y=2y'$ and use $|w_N(y')| \leq |y'|$ in $B_1$, to compute
\begin{align*}
(\tail_{p-1,sp+1}(\tilde w;0,1))^{p-1}&=2^{-2\upgamma}\int_{|y'|\ge1/2}\frac{|w_N(y')|^{p-1}}{|y'|^{n+sp+1}}\dd y'\\
&\le2^{-2\upgamma}\Big(\int_{|y'|\ge1/2}\frac{\dd y'}{|y'|^{n+2\upgamma}}+(C_1^*)^{p-1}\Big)=(C_1^{**})^{p-1} .
\end{align*}
Proposition~\ref{Prop 3.2} gives $\tilde w\in C^1(B_{1/16})$ and $[\nabla\tilde w]_{C^{\alpha_1}(B_{1/16})} \leq  C_3$. Since $\nabla\tilde w(x)=\nabla w_N(x/2)$,
$$
w_N\in C^1(B_{1/32}),\qquad|\nabla w_N(z)-\nabla w_N(z')|\le2^{\alpha_1}C_3\,|z-z'|^{\alpha_1}\quad\text{for }z,z'\in B_{1/32} .
$$
Now recall $u(y)=u(x_0)+(1-\delta)^N\varrho_N\,w_N\big((y-x_0)/\varrho_N\big)$, so $u\in C^1(B_{\varrho_N/32}(x_0))$ and $\nabla u(y)=(1-\delta)^N\,\nabla w_N\big((y-x_0)/\varrho_N\big)$ there. For $y,y'\in B_{\varrho_N/32}(x_0)$,
$$
|\nabla u(y)-\nabla u(y')| \leq (1-\delta)^N\,2^{\alpha_1}C_3\,\varrho_N^{-\alpha_1}\,|y-y'|^{\alpha_1} .
$$
By our choice, $(1-\delta)^N=(2^{K_0+1}\varrho_N)^{\alpha_0}$, and $|y-y'|^{\alpha_1} \leq \varrho_N^{\alpha_1-\alpha}|y-y'|^{\alpha}$ for $|y-y'|<\varrho_N$ and $\alpha \leq \alpha_1$. Hence
$$
|\nabla u(y)-\nabla u(y')|\le2^{\alpha_1+(K_0+1)\alpha_0}C_3\, \varrho_N^{\alpha_0-\alpha}\,|y-y'|^\alpha \leq  C_L|y-y'|^\alpha,
$$
since $\varrho_N\le1$ and $\alpha \leq \alpha_0$. This completes the proof.
\end{proof}
Now we complete the proof of Theorem~\ref{T4.1}.
\begin{proof}[Proof of Theorem~\ref{T4.1}]
First note that $u$ is differentiable at every point of $B_{1/2}$. 
This is a consequence of Lemma~\ref{L4.3}.
Applying the first condition of \eqref{ET4.1A} gives 
\begin{equation}\label{ET4.2B}
|\grad u|\leq 1 \quad \text{in}\;\; B_{1/2}.
\end{equation}

Let $x,y\in B_{1/2}$, $x\neq y$, and $d=|x-y|$. Let $N=N(x)$. If
$d\geq \varrho_0=2^{-K_0-1}$, then $|\grad u(x)-\grad u(y)|\le2\le2\cdot 2^{(K_0+1)\alpha}d^\alpha=2\cdot2^{(K_0+1)\alpha}|x-y|^\alpha$. So we suppose $d <\varrho_0$. Let $m\ge0$ be the integer with $\varrho_{m+1} \leq  d<\varrho_m$. If $m\leq N$ (this includes $N=\infty$),
and since $y\in B_{\varrho_m}(x)$, from \eqref{E4.8} we get
$$
|\grad u(x)|,\, |\grad u(y)| \leq (1-\delta)^m=(2^{K_0+1}\varrho_m)^{\alpha_0}=(2^{K_0+2}\varrho_{m+1})^{\alpha_0} \leq (2^{K_0+2}d)^{\alpha_0} .
$$
Hence $|\grad u(x)-\grad u(y)|\leq 2\cdot2^{(K_0+2)\alpha_0}d^{\alpha_0}\le2\cdot2^{(K_0+2)\alpha_0}d^{\alpha}$. On the other hand,
if $m>N$, we have $d<\varrho_m \leq \varrho_{N+1}=\frac{1}{2}\varrho_N$.
If $d<\varrho_N/32$, then $y\in B_{\varrho_N/32}(x)$ and Lemma \ref{L4.3}(b) gives $|\grad u(x)-\grad u(y)| \leq  C_L d^\alpha$.
If $\varrho_N/32 \leq  d<\frac{1}{2}\varrho_N$, then $y\in B_{\varrho_N}(x)$ and, applying \eqref{E4.8} with $j=N$, gives
$$
|\grad u(x)|,\, |\grad u(y)| \leq (1-\delta)^N=(2^{K_0+1}\varrho_N)^{\alpha_0} \leq (2^{K_0+6}d)^{\alpha_0}.
$$
Thus $|\grad u(x)-\grad u(y)|\le2\cdot2^{(K_0+6)\alpha_0}d^{\alpha}$.
Gathering all cases, we have $|\grad u(x)-\grad u(y)| \leq  C|x-y|^\alpha$ with $C=\max\{C_L,\, 2^{K_0+7}\}$, which depends only on $n,s,p$.  This proves Theorem \ref{T4.1}.
\end{proof}

Finally, we prove Theorem~\ref{T1.1}
\begin{proof}[Proof of Theorem~\ref{T1.1}]
Define
$$
\Lambda=\norm{u}_{L^\infty(B_2)}+\tail_{p-1,sp}(u;0,2) + \norm{f}_{C^{0,1}(B_2)}^{1/(p-1)} .
$$
If $\Lambda=0$, there is nothing to prove, so we assume $\Lambda>0$. Fix $z\in B_1$ and let $\bar u(x)=u(z+x/2)$.
By \eqref{scale} with $\lambda=1$, $\tau=\frac{1}{2}$ and $x_0=z$, the function $\bar u$ is a weak solution in $B_2$ of
$$
\fpLap \bar u=\bar f,\qquad\text{where}\; \; \bar f(x)=2^{-sp}f(z+x/2),
$$
and
$$
\|\bar f\|_{L^\infty(B_2)} \leq \|f\|_{L^\infty(B_2)},
\qquad[\bar f]_{C^{0,1}(B_2)}=2^{-sp-1}[f]_{C^{0,1}(B_1(z))}\leq [f]_{C^{0,1}(B_2)}.
$$
Hence $\norm{\bar f}_{C^{0,1}(B_2)}\leq
\norm{f}_{C^{0,1}(B_2)}\leq \Lambda^{p-1}$, and in particular,
$[\bar f]_{C^{0,1}(B_1)}\leq \Lambda^{p-1}$.
 
Substituting $y=2y'$ and splitting according to whether $\zeta=z+y'$ lies in $B_2$ (if $\zeta\notin B_2$ then $|y'| \geq|\zeta|-1 \geq\frac{1}{2}|\zeta|$),
$$
(\tail_{p-1,sp}(\bar u;0,2))^{p-1}=2^{-sp}\int_{|y'|\ge1}\frac{|u(z+y')|^{p-1}}{|y'|^{n+sp}}\dd y' \leq  C\|u\|_{L^\infty(B_2)}^{p-1}+C\,(\tail_{p-1,sp}(u;0,2))^{p-1} \leq  C\Lambda^{p-1},
$$
and in the same way, we would also have
$$
(\tail_{p-1,sp+1}(\bar u;0,1))^{p-1}=2^{-sp-1}\int_{|y'|\ge1/2}\frac{|u(z+y')|^{p-1}}{|y'|^{n+sp+1}}\dd y' \leq  C\Lambda^{p-1},
$$
using $|y'|^{-1}\leq 2$.
Applying \cite[Theorem~1.2]{BS25} to $\bar u$ and $\bar f$, we obtain
$$
[\bar u]_{C^{0,1}(B_1)} \leq  C\Big(\norm{\bar u}_{L^\infty(B_2)}+\tail_{p-1,sp}(\bar u;0,2)+\norm{\bar f}_{C^{0,1}(B_2)}^{1/(p-1)}\Big)\leq C\Lambda.
$$
Define
$$
M:=[\bar u]_{C^{0,1}(B_1)}+ \norm{\bar u}_{L^\infty(B_2)} +
\tail_{p-1,sp+1}(\bar u;0,1)+[\bar f]_{C^{0,1}(B_1)}^{1/(p-1)}\leq C\Lambda .
$$
By \eqref{scale}, $\bar u/M$ is a weak solution in $B_2$ with right-hand side $\bar f/M^{p-1}$, and it satisfies \eqref{ET4.1A}. Theorem \ref{T4.1} then gives $[\grad\bar u]_{C^\alpha(B_{1/2})} \leq  CM \leq  C\Lambda$. Since $\nabla\bar u(x)=\tfrac12\nabla u(z+x/2)$, scaling back
we arrive at
$$
u\in C^1(B_{1/4}(z)),\qquad|\nabla u| \leq  C\Lambda\, \text{ and }\, [\nabla u]_{C^\alpha(B_{1/4}(z))} \leq  C\Lambda\qquad\text{for every }z\in B_1 .
$$
Together with $\|u\|_{L^\infty(B_1)}\leq \Lambda$ this gives $\norm{u}_{C^{1,\alpha}(B_1)} \leq  C\Lambda$, which is Theorem \ref{T1.1}.    
\end{proof}

\section{$C^{1,\alpha}$ regularity with measurable source term}\label{S-Theorem 1.2}
In this section, we establish gradient H\"older regularity for the solution of
\begin{equation}\label{E5.1}
\fpLap u=f\quad \text{in}\; B_2,
\end{equation}
for $f\in L^q(B_2)$ with $q$ satisfying $sp-\frac{n}{q}>p-1$.
The main idea in obtaining the $C^{1,\alpha}$ regularity, is to use a standard local perturbation argument. Towards this goal, we introduce the space,
for $\Omega\Subset\Omega'\Subset \Rn$,
$$\bX^{s,p}_{g}(\Omega, \Omega')=\{v\in W^{s,p}(\Omega')\cap L^{p-1}_{sp}(\Rn)\; :\; v=g\; \text{in}\; \Omega^c\}.$$
Also, we say $w\in \bX^{s,p}_{g}(\Omega, \Omega')$ is a weak solution to 
\begin{equation*}
\begin{split}
\fpLap w&=0\quad \text{in}\; \Omega,
\\
 w&=g\quad \text{in}\; \Omega^c,
\end{split}
\end{equation*}
if for each $\varphi\in \bX^{s,p}_{0}(\Omega, \Omega')$ we have
$$\frac{1}{2}\iint_{\Rn\times\Rn} J_p(w(x)-w(y))(\varphi(x)-\varphi(y))\frac{\dx\,\dy}{|x-y|^{n+sp}}=0.$$

We need the following key lemma, which is basically a standard perturbation estimate.
\begin{lem}\label{L5.1}
Let $p\in (1,2), s\in (0, 1)$ and $\max\{1, \frac{n}{sp}\}<q\leq \infty$. Suppose that $u\in W^{s, p}_{\rm loc}(\Omega)\cap L^{p-1}_{sp}(\Rn)$ is a weak
solution to $\fpLap u = f$ in $\Omega$ for some $f\in L^q(\Omega)$. Consider $B_{2R}(x_0)\Subset \Omega$. 
Let $h\in \bX_u^{s,p}(B_R(x_0), B_{2R}(x_0))$ be the unique weak
solution to
\begin{equation}\label{EL5.1A}
\fpLap h=0 \quad \text{in}\; B_R(x_0), \quad h=u\quad \text{in}\; B^c_R(x_0).
\end{equation}
Then, for some constant $C=C(n,s,p,q)$, we have
\begin{equation}\label{EL5.1B}
\norm{u-h}_{L^\infty(B_R(x_0))}\leq C R^{sp-n/q} \norm{f}_{L^q(B_R(x_0))}
\left( {\rm osc}_{B_{2R}(x_0)} (u)+ R^{\frac{sp-n/q}{(p-1)}} \norm{f}^{1/(p-1)}_{L^q(B_R(x_0))}\right)^{2-p}.
\end{equation}
\end{lem}

\begin{proof}
Under our hypothesis on $q$, the existence of  a unique weak solution to \eqref{EL5.1A} follows from \cite[Proposition~2.12]{BLS18}. To prove \eqref{EL5.1B}, without any loss of generality, we may assume $R=1$ and $x_0=0$. Indeed, by letting $u_R(x)=R^{-\frac{sp-n/q}{p-1}} u(xR)$ and $h_R=R^{-\frac{sp-n/q}{p-1}} h(xR)$, we
see that
$$\fpLap u_R = R^{n/q} f(Rx) \quad \text{and}\quad \fpLap h_R=0\quad \text{in}\; B_1, \quad h_R=u_R\quad \text{in}\; B_1^c.$$
Moreover, $\norm{R^{n/q} f(R\cdot)}_{L^q(B_1)}=\norm{f}_{L^q(B_R)}$. Thus, having established \eqref{EL5.1B} in $B_1$, would provide the estimate for all $R>0$.

We denote by $\omega_0= {\rm osc}_{B_{2}} (u)$ and $F=\norm{f}_{L^q(B_1)}$.
For $\omega\geq \omega_0$, to be fixed later, we 
define $\psi=u-h$ and for $k\geq 0$,
$$\psi_k=\min\{(\psi-k)_+, \omega\}, \quad A_k=\{\psi>k\}.$$
From the definition we have $A_k\subset B_1$. Again, since $t\mapsto \min\{(t-k)_+, \omega\}$ nondecreasing, we have
$$
(\psi(x)-\psi(y))(\psi_k(x)-\psi_k(y))=|\psi(x)-\psi(y)||\psi_k(x)-\psi_k(y)|\geq 0.
$$

Note that $\psi_k\in W^{s,p}(B_2)$ and $\psi_k=0$ in $B^c_1$.
Thus $\psi_k\in \bX^{s,p}_0(B_1, B_2)\cap W^{s,p}_0(B_2)$, and a valid test function for \eqref{EL5.1A} and the equation
$\fpLap u = f$. Thus,
\begin{equation}\label{01}
\iint_{\Rn\times\Rn}\frac{(J_p(u(x)-u(y))-J_p(h(x)-h(y)))(\psi_k(x)-\psi_k(y))}{|x-y|^{n+sp}}\dx\dy=2 \int_{\Rn} f(x)\psi_k(x)\dx.
\end{equation}
Using \eqref{InqB} and the fact $|h(x)-h(y)|\leq \omega + |\psi(x)-\psi(y)|$ in
$B_2$, we get for $x, y\in B_2$ that
\begin{align*}
&(J_p(u(x)-u(y))-J_p(h(x)-h(y))) (\psi_k(x)-\psi_k(y))
\\
&\quad= (J_p(h(x)-h(y)+\psi(x)-\psi(y))-J_p(h(x)-h(y)))(\psi_k(x)-\psi_k(y))
\\
&\quad \geq c_p (|h(x)-h(y)|+|\psi(x)-\psi(y)|)^{p-2} (\psi(x)-\psi(y))(\psi_k(x)-\psi_k(y))
\\
&\quad \geq c_p (\omega +2|\psi(x)-\psi(y)|)^{p-2} |\psi(x)-\psi(y)||\psi_k(x)-\psi_k(y)|,
\end{align*}
where in the third line we use the fact that $(\psi(x)-\psi(y))(\psi_k(x)-\psi_k(y))\geq 0$. The same estimate also shows that the 
integrand on the LHS of \eqref{01} is nonnegative. Again, for 
$\hat{g}(t):=(\omega +2t)^{p-2}t$, we have $\hat{g}'(t)=(\omega +2t)^{p-3}(\omega + 2(p-1)t)>0$
for $t\geq 0$. Therefore, since $|\psi_k(x)-\psi_k(y)|\leq |\psi(x)-\psi(y)|$, we get
\begin{align*}
 \hat{g}(|\psi(x)-\psi(y)|)\geq \hat{g}(|\psi_k(x)-\psi_k(y)|)\geq (3 \omega)^{p-2}|\psi_k(x)-\psi_k(y)|,  
\end{align*}
using the fact $|\psi_k(x)-\psi_k(y)|\leq \omega$. Gathering them in \eqref{01} we get the following lower bound for the LHS
\begin{align*}
&\iint_{\Rn\times\Rn}\frac{(J_p(u(x)-u(y))-J_p(h(x)-h(y)))(\psi_k(x)-\psi_k(y))}{|x-y|^{n+sp}}\dx\dy
\\
&\quad \geq 
C \omega^{p-2} \iint_{B_2\times B_2} \frac{(\psi_k(x)-\psi_k(y))^2}{|x-y|^{n+sp}}\dx\dy.
\end{align*}
 Inserting it in the equation above gives us 
\begin{equation}\label{EL5.1C}
\iint_{B_2\times B_2}\frac{(\psi_k(x)-\psi_k(y))^2}{|x-y|^{n+sp}}\dx\dy\leq C \omega^{2-p}\int_{\Rn} |f(x)\psi_k(x)|\dx.
\end{equation}
Since $\psi_k$ is supported in $B_1$, we get from above
$$\frac{|B_2\setminus B_1|}{3^{n+sp}} \int_{B_2}|\psi_k(x)|^2\dx\leq \iint_{B_2\times B_2}\frac{(\psi_k(x)-\psi_k(y))^2}{|x-y|^{n+sp}}
\dx\,\dy\leq C \omega^{2-p} \int_{\Rn} |f(x)\psi_k(x)|\dx,
$$
and
$$[\psi_k]_{H^{sp/2}(\Rn)}\leq [\psi_k]_{H^{sp/2}(B_2)} + C \norm{\psi_k}_{L^2(B_2)}.$$
Combining these in \eqref{EL5.1C} and using fractional Sobolev inequality we arrive at
\begin{equation}\label{EL5.1D}
\norm{\psi_k}^2_{L^r(B_1)}\leq C \omega^{2-p} \int_{\Rn} |f(x)\psi_k(x)|\dx,
\end{equation}
where $r=\frac{2n}{n-sp}$ if $sp<n$, or any number in $(2q', \infty)$ if $sp\geq n$. Since $q>\frac{n}{sp}$, we get $r/2> q'$.
Applying H\"older we estimate the right-hand side as
$$\int_{\Rn} |f(x)\psi_k(x)|\dx\leq \norm{f}_{L^q(B_1)}\norm{\psi_k}_{L^{q'}(B_1)}\leq F\norm{\psi_k}_{L^{r}(B_1)}|A_k|^{\frac{1}{q'}-\frac{1}{r}},$$
where $A_k=\{\psi_k>0\}=\{\psi>k\}$. For $k<t<k+\omega$, we have $\psi_k>t-k$ on $A_t$, giving us
$\norm{\psi_k}_{L^r(B_1)}\geq (t-k) |A_t|^{\frac{1}{r}}$. Using \eqref{EL5.1D}, 
$$ |A_t|\leq \frac{(C \omega^{2-p} F)^r}{(t-k)^r}|A_k|^{\frac{r}{q'}-1}\quad \text{for all}\;\; k<t<k+\omega,$$
provided $\norm{\psi_k}_{L^{r}(B_1)}>0$ (or equivalently, $|A_k|>0$). Write $\frac{r}{q'}-1=1+\theta$, for some $\theta>0$, and define $k_j=M(1-2^{-j})$,
$A_j=A_{k_j}$. We may assume $F>0$, otherwise $\psi=0$ and there is nothing to prove. Consider $M\in (0, 2\omega)$, so that $k_{j+1}-k_j\leq M/2<\omega$. We assume that $|\{\psi>M\}|>0$, otherwise there is nothing to prove.
Then $|A_j|\neq 0$ for all $j$ and we get
$$ |A_{j+1}|\leq \frac{(2C \omega^{2-p} F)^r}{M^r} 2^{rj}|A_j|^{1+\theta}\quad \text{for all}\; j\geq 0.$$
Now, if we choose $M\geq C_1 \omega^{2-p} F$, with some $C_1$ large, from \cite[Lemma 7.1]{Giu03} we get $|A_{j+1}|\to 0$ as $j\to \infty$, proving $u-h\leq M$ in $B_1$.
We take 
$$\omega =\omega_0 + (C_1F)^{\frac{1}{p-1}}\quad \text{and}\quad M= C_1 \omega^{2-p} F.$$
This also implies $C_1 F\leq \omega^{p-1}$, leading to $M\leq \omega< 2\omega$, which is the constrained imposed on $M$.
Similarly, we also prove $u-h\geq -M$ in $B_1$. This concludes the lemma.
\end{proof}

Now we complete the proof of Theorem~\ref{T1.2}
\begin{proof}[Proof of Theorem~\ref{T1.2}]
Set
$$
\Lambda := \norm{u}_{L^\infty(B_2)} + \tail_{p-1,sp}(u; 0, 2) + \norm{f}^{1/(p-1)}_{L^q(B_2)}
\qquad \text{and} \quad	\eta := \frac{sp-n/q}{p-1}-1 > 0.
$$
Let $\tilde\alpha\in(0,1)$ denote the $C^{1,\tilde\alpha}$ regularity exponent from Theorem~\ref{T1.1}. By \cite[Theorem~1.2]{GL24}, for every $\gamma\in(0,1)$, there exists a constant $C_\gamma>0$ depending on $n, s, p, q,$ and $\gamma$ such that
\begin{equation}\label{ET5.2B}
[u]_{C^{0, \gamma}(B_{7/4})}\leq C_\gamma \Lambda.
\end{equation}
We choose $\gamma\in (0, 1)$ sufficiently close to $1$ so that
\begin{equation}\label{alpha}
	\eta_0:= (1+\eta) (p-1)+\gamma(2-p)-1\in (0,1),\qquad \alpha := \frac{\tilde\alpha\eta_0+\gamma-1}{2+\eta_0+\tilde\alpha-\gamma}\in (0, 1),
\end{equation}
Now fix $x_0\in B_{3/2}$ and $R\in (0, 1/8)$, and let $h=h_R$ be the perturbed function defined by \eqref{EL5.1A} in $B_R(x_0)$. From \eqref{ET5.2B} we have
${\rm osc}_{B_{2R}(x_0)}(u)\leq C_\gamma \Lambda R^\gamma$ and $R^{\eta+1} \norm{f}^{1/(p-1)}_{L^q(B_R(x_0))}\leq R^{\eta+1} \Lambda$.
Thus, by Lemma~\ref{L5.1}, we have
\begin{equation}\label{ET5.2C}
	\norm{u-h_R}_{L^\infty(B_R(x_0))}\leq C (\Lambda R^{\eta+1})^{p-1} ((\Lambda R^\gamma)^{2-p})\leq C \Lambda R^{(1+\eta)(p-1) +\gamma(2-p)}= C \Lambda R^{1+\eta_0}
\end{equation}
Combining \eqref{ET5.2B} and \eqref{ET5.2C} yields
\begin{align*}
	\norm{h_R-u(x_0)}_{L^\infty(B_R(x_0))} 
	&\leq \norm{u-h_R}_{L^\infty(B_R(x_0))} + \norm{u-u(x_0)}_{L^\infty(B_R(x_0))} \\
	&\leq C \Lambda (R^{1+\eta_0} + R^\gamma) \leq C \Lambda R^{\gamma},
\end{align*}
where we used that $\gamma < 1 < 1+\eta_0$ and $R<1$. Since $h_R = u$ in $B^c_R(x_0)$, splitting the tail integral at $|y-x_0|=1/8$ and applying \eqref{ET5.2B} gives
\begin{align*}
	\big(\tail_{p-1,sp}(h_R-u(x_0); x_0, R)\big)^{p-1} 
	&= \int_{|y-x_0|>R}\frac{|u(y)-u(x_0)|^{p-1}}{|y-x_0|^{n+sp}}\dy \\
	&\leq  (C_\gamma \Lambda)^{p-1}\int_{R<|y-x_0|\leq 1/8}\frac{|y-x_0|^{\gamma(p-1)}}{|y-x_0|^{n+sp}}\dy \\
	&\qquad + \int_{|y-x_0|>1/8}\frac{|u(y)-u(x_0)|^{p-1}}{|y-x_0|^{n+sp}}\dy \\
	&\leq C  \Lambda^{p-1}\int_R^{1/8} t^{\gamma(p-1)-sp-1}\dt \\
	&\qquad + C  \Big(\norm{u}^{p-1}_{L^\infty(B_2)} + \big(\tail_{p-1,sp}(u; 0, 2)\big)^{p-1}\Big) \\
	&\leq C \Lambda^{p-1} R^{\gamma(p-1)-sp},
\end{align*}
	noting that $\gamma(p-1) < p-1 < sp$, so the radial integral is bounded by $C R^{\gamma(p-1)-sp}$.
	Hence
$$
\tail_{p-1,sp}(h_R-u(x_0); x_0, R)\leq C \Lambda R^{\gamma-\frac{sp}{p-1}}.
$$
	
Next, define the rescaled function
$$
w(x) := R^{-\gamma}\big(h_R(x_0 + \frac{R}{2}x)- u(x_0)\big).
$$
By \eqref{EL5.1A} and the preceding estimates, $w$ satisfies
$$
\fpLap w = 0 \quad \text{in } B_2, \qquad \text{with} \qquad \norm{w}_{L^\infty(B_2)} + \tail_{p-1,sp}(w; 0, 2)\leq C \Lambda.
$$
Applying Theorem~\ref{T1.1} to $w$ and scaling back to $h_R$, we obtain
\begin{equation}\label{ET5.2D}
\norm{\grad h_R}_{L^\infty(B_{R/4}(x_0))} + R^{\tilde\alpha} [\grad h_R]_{C^{0,\tilde\alpha}(B_{R/4}(x_0))}\leq C \Lambda R^{\gamma-1}.
\end{equation}
	
Now let $0 < r \leq R/4$. Using \eqref{ET5.2C} and \eqref{ET5.2D}, we estimate
\begin{align*}
&\sup_{B_r(x_0)}|u(x)-u(x_0)-\grad h_R(x_0)\cdot (x-x_0)|
\\
&\leq 2 \sup_{B_r(x_0)}|u-h_R| + \sup_{B_r(x_0)}|h_R(x)-h_R(x_0)-\grad h_R(x_0)\cdot (x-x_0)| \\
&\leq C \Lambda \big(R^{1+\eta_0} + r^{1+\tilde\alpha} R^{\gamma-1-\tilde\alpha}\big).
\end{align*}
To balance the two terms on the right-hand side, we choose
$$
 r:= R^{\frac{2+\eta_0+\tilde\alpha-\gamma}{1+\tilde\alpha}},
$$
so that $R^{1+\eta_0} = r^{1+\alpha}$ with $\alpha$ defined as in \eqref{alpha}. Since $\gamma < 1 < 1+\eta_0$,
 the exponent $\frac{1+\tilde\alpha}{2+\eta_0+\tilde\alpha-\gamma}$ is strictly less than $1$. Thus, there exists $r_\circ \in (0, 1/32)$ such that $r \leq R/4$ and $R < 1/8$ whenever $r \in (0, r_\circ]$. For all such $r$, we conclude that
$$
\sup_{B_r(x_0)}|u(x)-u(x_0)-\grad h_R(x_0)\cdot (x-x_0)|\leq C \Lambda r^{1+\alpha}.
$$
By Campanato's characterization of $C^{1,\alpha}$ spaces, this implies $\norm{u}_{C^{1, \alpha}(B_{r_\circ}(x_0))}\leq C \Lambda$. Finally, \eqref{ET5.2A} follows from a standard covering argument over $B_1$.
\end{proof}

\vspace{.2in}

\subsection*{Acknowledgement}
A. Biswas was partially supported by an ANRF-ARG grant ANRF/ARG/
2025/000019/MS.

\subsection*{Data Availability}  All data generated or analyzed during this study are included in this published article.
\medskip

\noindent{\bf Declarations}
\subsection*{Conflicts of Interest}  The authors declare that they have no conflict of interest to this work.

\subsection*{Use of AI} 
Claude (Opus 5.5) was used to simplify the proofs of \cite{GJS25} which helped the authors to build a proof for the subquadratic case.


\end{document}